%% file: main.tex
\documentclass[11pt,a4paper]{article}
\usepackage[margin=1in]{geometry}
\usepackage[utf8]{inputenc}
\DeclareUnicodeCharacter{FF0E}{.}
\usepackage{amsmath,amssymb,amsfonts}
\usepackage{graphicx}
\usepackage{authblk}
\usepackage{hyperref}
\usepackage{xcolor}
\usepackage[backend=biber,style=numeric,sorting=none]{biblatex}
\usepackage{color,graphicx}
\usepackage{algorithm}
\usepackage{algpseudocode}
\usepackage{caption}
\usepackage{subcaption}
\usepackage{xcolor}
\usepackage{bm}
\usepackage{comment} 
\usepackage{tikz}
\usetikzlibrary{positioning,arrows.meta,calc}
\usepackage{cancel}
\usepackage{todonotes}
\usepackage{amsthm}

\newtheorem{theorem}{Theorem}
\newtheorem{lemma}{Lemma}
\newtheorem{remark}{Remark}

\newtheorem{corollary}{Corollary}

\title{Iterative Ensemble Conjugate Transform Inversion (ECTI): Noise-Free Analysis and Application to Non-Gaussian Parameter Estimation Problems}

\author[1]{Jonathan Valyou\thanks{Corresponding author: jmv18b@fsu.edu}}
\author[2]{Hristo G. Chipilski}
\author[3]{Elizabeth Carlson}
\author[4]{Ricardo Baptista}
\author[1]{Sanghyun Lee}

\affil[1]{Department of Mathematics, Florida State University, Tallahassee, FL, USA}
\affil[2]{Department of Scientific Computing, Florida State University, Tallahassee, FL, USA}
\affil[3]{Department of Mathematics, Oregon State University, Corvallis, OR, USA}
\affil[4]{Department of Statistical Sciences, University of Toronto, Toronto, ON, CAN}

\date{\today}

\begin{document}

\maketitle

\input{sections/abstract.tex}

\input{sections/introduction.tex}
\input{sections/background.tex}
\input{sections/ECTI.tex}
\input{sections/analysis.tex}

\input{sections/results.tex}
\input{sections/conclusion.tex}

\printbibliography

\end{document}

%% file: sections/abstract.tex
\begin{abstract}
Inverse problems are commonly formulated and solved for estimating and calibrating model parameters. The Ensemble Kalman Inversion (EKI) is a Bayesian method widely utilized for solving inverse problems due to its derivative-free nature. While EKI has theoretical guarantees for parameter recovery with linear forward models, it may not always 
capture the true parameters when the forward model exhibits strong nonlinear behavior or when the underlying parameter distribution is non-Gaussian. To address these limitations, we formulate a novel iterative ensemble inversion framework which uses measure transport tools to generalize EKI to non-Gaussian settings. The resulting continuous-time Ensemble Conjugate Transform Inversion (ECTI) constructs adaptive transformations between a potentially complex parameter space and a latent Gaussian space.  The method aims to better capture the posterior distributions given non-Gaussian priors and likelihoods while maintaining an ensemble-based, derivative-free framework.  We demonstrate existence, uniqueness, and convergence properties of the proposed method in the noise-free setting.  Numerical examples show that ECTI recovers the standard EKI formulation under linear-Gaussian assumptions, improve algorithm performance against EKI in non-Gaussian regimes, and validate the algorithm's analytical properties from the developed noiseless theory.  
\end{abstract}

%% file: sections/introduction.tex
\section{Introduction}
Inverse problems are commonly formulated and solved for parameter estimation in both physics-based and statistical models. Specifically, they arise in applications such as subsurface fluid dynamics and meteorological modeling \cite{Kitanidis1995, Tarantola2005, Kaipo2005, Evensen2009}. A classical approach to parameter estimation formulates the problem using the Bayesian 
framework to represent uncertainty in the parameters~\cite{Stuart2010}. One typical method for solving Bayesian inverse problems is Markov Chain Monte Carlo (MCMC), which can asymptotically generate samples from the exact posterior distribution \cite{Metropolis1953, Hastings1970}. However, these methods can be computationally expensive. For example, MCMC typically requires many forward model evaluations, often on the order of $10^5$ or greater, making it computationally prohibitive for high-dimensional problems \cite{Dashti2017}.

As an alternative, ensemble-based data assimilation methods have shown promising results for 
these parameter estimation tasks due to their simplistic formulation, theoretically grounded framework, and derivative-free nature. In particular, the Ensemble Kalman Inversion (EKI) method has been utilized to solve such tasks~\cite{Iglesias2013}.  Extensive analysis has been accomplished to demonstrate convergence to the true parameters for estimation tasks and its wellposedness properties \cite{Schillings2016, Schillings2017, Blomker2019}. Moreover, the analytical studies of EKI have motivated its use as a derivative-free optimization method, and shown its applicability for estimation tasks in machine learning~\cite{Kovachki2019, Dunbar2021}.

While EKI and related algorithms provide accurate solutions to inverse problem  under linear-Gaussian assumptions, inaccuracies begin to appear when the problem conditions may be nonlinear or non-Gaussian. 
Some early work exploring potential data misfit and improving the framework's robustness had been achieved through regularized or localized EKI methods~\cite{Chada2019, Tong2023}. Specifically, nonlinear problems have been explored in~\cite{Weissmann2022, Liu2025} as well as methods to accelerate EKI in~\cite{Vernon2025}.

There have been several works aiming to perform data assimilation under non-Gaussian conditions.  Early works often considered specific non-Gaussian 
families such as log-normal distributions \cite{Fletcher2006}.  Other early explorations involved only assuming non-Gaussian conditions in observation space \cite{Anderson2010}.  More recently, advances in transport-based inference and normalizing flows have provided representation of complex probability distributions through invertible transformations of simpler distribution classes \cite{Spantini2018, Whang2020, Papamakarios2021, Spantini2022}, while machine learning approaches have extended these ideas to filtering updates and conditional flow maps for posterior sampling in inverse problems \cite{Bach2026, Mammadov2026}.

Building upon these recent advancements, the work of \cite{Chipilski2025} developed a Conjugate Transform Filter (CTF) as a theoretical data assimilation framework incorporating measure
transport to characterize 
non-Gaussian distributions.
An ensemble-based approach referred to as the Ensemble Conjugate Transform Filter (ECTF) was also introduced in this study and validated through idealized statistical examples. Independently, normalizing flow annealed Kalman-based updates in Bayesian inverse problems have begun to be explored and have shown promising results \cite{Grumitt2023}. 
In this study, we aim to translate the CTF theory based upon dynamic state estimation to a static parameter estimation setting. The practical implementation of our framework in this paper is inspired by the Flow Annealed Kalman Inversion (FAKI) \cite{Grumitt2023} method, which uses normalizing flows as a specific transport map parameterization.

In the present work, we develop Ensemble Conjugate Transform Inversion (ECTI), a novel ensemble-based data assimilation method for parameter estimation that incorporates transport to address non-Gaussianity. We start from the general Bayesian problem and derive the resulting update equations after making transport approximations on the prior and the likelihood.  A primary motivation for the iterative ECTI framework is to have an algorithm that is computationally less expensive than MCMC, but more accurate than EKI. There are two primary contributions. First, we introduce the novel ECTI framework and demonstrate that it is suitable for inverse problems with underlying non-Gaussian distributions.  Second, we establish theoretical analysis on the existence, uniqueness, and convergence behavior in the noise-free setting. 

The remainder of the paper is organized as follows.  Section \ref{sec:Background} will present necessary background on inverse problems, the EKI algorithm, and measure transport along with defined assumptions. Section \ref{sec:ECTI} derives and presents the ECTI method. Section \ref{sec:Analysis} establishes the solution properties under the ECTI framework in the absence of noise. Section \ref{sec:NumericalExamples} validates and illustrates ECTI and its properties under several constructed inverse problems. Finally, Section \ref{sec:Conclusion} discusses the significant contributions of this paper and future directions.

%% file: sections/background.tex
\section{Background}
\label{sec:Background}

In this section, we provide relevant background for formulating and analyzing the ECTI framework.  In Section \ref{sec:Inv}, we introduce the general form of the inverse problem.  Section \ref{sec:SSM} gives the underlying state-space model which is necessary to specify the relationships between unknown parameters, the forward model, and observations.  Then, Section \ref{sec:EKI} states the Ensemble Kalman Inversion (EKI) method of which its update equations are derived from the state-space model.  Finally, Section \ref{sec:MTMaps} defines the general measure transport and provides the necessary fundamentals needed for understanding the ECTI framework.

\subsection{Inverse Problems/Parameter Estimation}
\label{sec:Inv}

We consider the general inverse problem of determining an unknown set of parameters ${\bf u} \in \mathcal{U}$ given observational data ${\bf y} \in \mathcal{Y}$ that satisfies the equation
\begin{equation}
    {\bf y} = \mathcal{G}({\bf u}) + \boldsymbol{\eta}
    \label{eq:inv},
\end{equation}
where the continuous mapping $\mathcal{G}:\mathcal{U}\rightarrow\mathcal{Y}$ defines the forward operator between 
the parameter space $\mathcal{U}$ and the observation space $\mathcal{Y}$, and where $\boldsymbol{\eta}$ is the observation noise. It is worth noting that $\mathcal{U}$ and $\mathcal{Y}$ are chosen to be separable Hilbert spaces to allow both finite- and infinite-dimensional representations of Bayes theorem.

Inverse problems of the form in \eqref{eq:inv} are present in several scientific and engineering applications, particularly in parameter estimation for systems governed by ordinary differential equations (ODE) and partial differential equations (PDE) \cite{Vogel2002, Tarantola2005, Ramsay2007, Stuart2010, Xun2013}.  Typically, these problems are ill-posed making existence, uniqueness, and continuous dependence of solutions on data difficult to guarantee.  

To circumvent this challenge, regularization is often needed in the solution of inverse problems. This regularization can be implicitly applied through a Bayesian approach by providing prior knowledge about the parameter ${\bf u}$ and quantifying uncertainty in the solution. 
In this case, we define the prior distribution as $\pi({\bf u})$ and the conditional probability density of the observations given the parameters as $\pi({\bf y}|{\bf u})$, which is known as the likelihood function. Applying Bayes' rule gives the posterior distribution $\pi({\bf u}|{\bf y})$ and the statistically quantified solution to~\eqref{eq:inv} as
\begin{equation}
    \pi({\bf u}|{\bf y}) \propto \pi({\bf u}) \pi({\bf y}|{\bf u}).
\end{equation}

In practice, a numerical method is needed to quantify and sample from $\pi({\bf u}|{\bf y})$.  In the next two subsections, we will introduce an existing framework for representing the posterior distribution that will form the basis of our framework.  For the rest of the paper, we will take $\mathcal{U} = \mathbb{R}^m$ so there are $m$ unknown parameters.

\subsection{Linear-Gaussian State-Space Models}
\label{sec:SSM}

Algorithms in the Kalman filtering family of data assimilation methods typically maintain a Gaussian distribution over the system's unknown true state. These methods iteratively update state estimates over a sequence of data assimilation cycles $k=0,1,...,K$, where $K$ is the final data assimilation cycle.  For the given inverse problem in \eqref{eq:inv}, at each discrete data assimilation cycle, 
we aim to estimate the unknown parameter with a Gaussian prior distribution ${\bf u}_k \sim \mathcal{N}({\bf \bar{u}}_k, P^u_k),$
where  
${\bf \bar{u}}_k \in \mathbb{R}^m$ is the mean parameter estimate and $P^u_k \in \mathbb{R}^{m \times m}$ is the associated symmetric positive semidefinite covariance matrix.  To enable a continuous-time formulation of the inverse problem, we can reformulate it through a state-space model denoting the assumptions and interactions between unknown parameters and observations.  
The state-space model provides a form that is suitable for the Ensemble Kalman Inversion (EKI) method. In order to update the parameters through EKI, it is necessary to keep track of the predicted observations $\mathcal{G}({\bf u}_k) \in \mathbb{R}^n$ with $n$ observation components where $\mathcal{G}: \mathbb{R}^m \rightarrow \mathbb{R}^n$. Therefore, we form the following augmented state vector
\begin{equation}
    {\bf x}_k = \begin{bmatrix}
        {\bf u}_k \\
        \mathcal{G}({\bf u}_k)
    \end{bmatrix} \in \mathbb{R}^{m+n}.
\end{equation}

Following standard EKI assumptions, ${\bf x}_k$ is assumed to be jointly Gaussian such that
    ${\bf x}_k \sim \mathcal{N}({\bf \bar{x}}_k, P^{x}_k)$,
where 
${\bf \bar{x}}_k$ is the mean state estimate and $P^{x}_k \in \mathbb{R}^{(m+n) \times (m+n)}$ is the associated symmetric positive semidefinite covariance matrix.  It then follows that the marginal distributions of ${\bf u}_k$ and $\mathcal{G}({\bf u}_k)$ are also Gaussian.

We now can formulate the standard linear-Gaussian state-space model that underlies the EKI algorithm, which consists of two equations.  Typically for data assimilation (i.e., filtering and smoothing) algorithms, the first step is to evolve the state evolution (forecast) model. However, in this case, we have a static setup for the unknown parameters so the state equation is static in time as
\begin{equation}
    {\bf x}_{k} = {\bf x}_{k-1}.
    \label{eq: state_equation}
\end{equation}

The second step in standard data assimilation algorithms  incorporates the observational data. The discretized form of the observation model~$\eqref{eq:inv}$ is denoted as 
\begin{equation}
    {\bf y} = H{\bf x}_k + \boldsymbol{\epsilon}_k,
    \label{eq:obs-eq}
\end{equation}
where ${\bf y} \in \mathbb{R}^p$ is the random discretized observation vector, $H = \begin{bmatrix}
    0 & I
\end{bmatrix} \in \mathbb{R}^{p \times (m+n)}$ is the observation operator for the augmented state space with $I \in \mathbb{R}^{p \times n}$ as the observation operator for the state space without parameters, and $\boldsymbol{\epsilon}_k \sim \mathcal{N}({\bf 0},R)$ are discretized observational error with observation covariance $R \in \mathbb{R}^{p \times p}$. Consequently, we formulate the observation likelihood as 
    ${\bf y}|{\bf x}_k \sim \mathcal{N}(H{\bf{x}}_k,R)$.
Note, that $R$ is typically fixed and time-independent. In EKI, the effective observation error covariance is often inflated to $R_k=R/\alpha$ where $0\leq\alpha\leq1$.  This will be further elaborated and formally fixed in Section \ref{sec:EKI}.

To initialize the algorithm, we choose an initial parameter distribution ${\bf u}_0 \sim \mathcal{N}({\bf \bar{u}}_0, P^u_0)$.  Under this state-space model, we next discuss the setup and iterative process of EKI.

\subsection{Ensemble Kalman Inversion}
\label{sec:EKI}

The EKI algorithm 
operates under linear-Gaussian conditions to iteratively estimate the parameters using the state-space model as presented in Section \ref{sec:SSM}. For inverse problems with a degree of nonlinearity (e.g., in the forward model), EKI is frequently applied by using an ensemble to approximate the underlying state distribution. That is, at an iteration step $k$, EKI represents the state space distribution of ${\bf{x}}_k$ by an ensemble of $N$ parameter vectors:
\begin{equation}
    X_k = \begin{bmatrix}
        {\bf x}_{1,k} & {\bf x}_{2,k} & \dots & {\bf x}_{N,k}
    \end{bmatrix} \in \mathbb{R}^{(m+n) \times N}.
    \label{eq: ensemble}
\end{equation}

Similar to the other members of the Kalman filtering family of algorithms, it consists of a forecast step and an analysis step.  The EKI forecast step is performed by propagating each ensemble member of the state estimate according to the state equation in Equation \eqref{eq: state_equation} at the $k$-th iteration step. That is, 
\begin{equation}
    {\bf x}^f_{i,{k}} = {\bf x}_{i,{k-1}}, \qquad {\bf x}_{i,k-1} = \begin{bmatrix}
        {\bf u}_{i,k-1} \\
        \mathcal{G}({\bf u}_{i,k-1})
    \end{bmatrix} \in \mathbb{R}^{m+n},\qquad i=1,...,N.
    \label{eq: forecast_step}
\end{equation}

Since the parameters are static, the forecast step leaves each ensemble member unchanged. Then, the analysis step of EKI utilizes the observation equation in \eqref{eq:obs-eq} to determine how closely each predicted observation ensemble member $\mathcal{G}({\bf u}_{i,k})$ is to the observation ${\bf y}$. To do so, we define the state mapped to the observation space:
\begin{equation}
    Z_k = \begin{bmatrix}
        {\bf z}_{1,k} & {\bf z}_{2,k} & \dots & {\bf z}_{N,k}
    \end{bmatrix} =  \begin{bmatrix}
        H{\bf x}_{1,k}^f & H{\bf x}_{2,k}^f & \dots & H{\bf x}_{N,k}^f
    \end{bmatrix}\in \mathbb{R}^{p \times N}.
    \label{eq: Z_k}
\end{equation}
To perform the analysis step, we define the following covariance matrices:
\begin{align}
    P_{x z} = \frac{1}{N-1} \sum_{i=1}^{N} ({\bf x}_{i,k}^f - \bar{{\bf x}}_k)({\bf z}_{i,k} - {\bar{\bf z}}_k)^T, \qquad
    P_{z z} = \frac{1}{N-1} \sum_{i=1}^{N} ({\bf z}_{i,k} - {\bar{\bf z}}_k)({\bf z}_{i,k} - {\bar{\bf z}}_k)^T \label{eq: p_zz},
\end{align}
where the means are given by
    $\bar{{\bf x}}_k = \frac{1}{N} \sum_{i=1}^{N} {{\bf x}}_{i,k}^f$ and 
    ${\bar{\bf z}}_k = \frac{1}{N} \sum_{i=1}^{N} {\bf z}_{i,k}$.
Utilizing \eqref{eq: p_zz}, we can define the Kalman Gain $K_k \in \mathbb{R}^{(m+n) \times p}$, a weight matrix in EKI that determines how heavily the observation ${\bf y}$ should be considered when adjusting the ensemble $X_k^f$, as $K_k = P_{x z}(P_{z z}+R_k)^{-1}$.
Then, the ensemble of parameters is updated in the analysis step as
\begin{equation}
    X_{k} = X_k^f + K_k (Y - Z_k) \quad \text{where} \quad Y = \begin{bmatrix}
        {\bf y}_1 & {\bf y}_2 & ... & {\bf y}_N
    \end{bmatrix} \in \mathbb{R}^{p \times N}
\end{equation}
such that
$
    {\bf y}_i = {\bf y} + \boldsymbol{\epsilon}_i$ given $\boldsymbol{\epsilon}_i \sim \mathcal{N}({\bf 0}, R_k).
$

\begin{algorithm}[]
\caption{Ensemble Kalman Inversion (EKI)}
\label{alg:EKI}
\begin{algorithmic}[1]

\Require
Initial ensemble
$ X_0=
\{{\bf x}_{i,0}\}_{i=1}^{N}$, forward operator $\mathcal{G}$
observation ${\bf y}$,
observation covariance $R$,
observation operator $H = \begin{bmatrix}0 & I\end{bmatrix}$, and 
final iteration $K$ with $h=\frac{1}{K}.$

\For{$k=1,\ldots,K$}

\State \textbf{Forecast Step:}

\State Compute
${\bf x}_{i,k}^{f}
= \begin{bmatrix}
    {\bf u}_{i,{k-1}} \\
    \mathcal{G}({\bf u}_{i,{k-1}})
\end{bmatrix}, \qquad i=1,...,N.$

\State Compute predicted observations:
$
{\bf z}_{i,k}
=
H{\bf x}_{i,k}^{f},
\qquad
i=1,\ldots,N.
$

\State Compute ensemble means:
$
\bar{\bf x}_k
=
\frac1N
\sum_{i=1}^{N}
{\bf x}_{i,k}^{f},
\qquad
\bar{\bf z}_k
=
\frac1N
\sum_{i=1}^{N}
{\bf z}_{i,k}.
$

\State Compute sample covariances:

$
P_{x z} = \frac{1}{N-1} \sum_{i=1}^{N} ({\bf x}_{i,k}^f - \bar{{\bf x}}_k)({\bf z}_{i,k} - {\bar{\bf z}}_k)^T,$
$\qquad P_{z z} = \frac{1}{N-1} \sum_{i=1}^{N} ({\bf z}_{i,k} - {\bar{\bf z}}_k)({\bf z}_{i,k} - {\bar{\bf z}}_k)^T.
$

\State Compute Kalman gain:
$
K_k
=
P_{xz}
\left(P_{zz}+h^{-1}R\right)^{-1}.
$

\State Generate perturbed observations:
$
{\bf y}_i
=
{\bf y}
+
\boldsymbol{\epsilon}_i,
\qquad
\boldsymbol{\epsilon}_i
\sim
\mathcal N
\left(
{\bf 0},
h^{-1} \cdot R
\right).
$

\State \textbf{Analysis Step:}
\State Compute $
{\bf x}_{i,k}
=
{\bf x}_{i,k}^{f}
+
K_k
({\bf y}_i-{\bf z}_{i,k}),
\qquad
i=1,\ldots,N.
$

\EndFor

\State \Return $X_{K}$

\end{algorithmic}
\end{algorithm}

In inverse problems, there is commonly only a single observation ${\bf y}$ for all EKI iterations $k=1,...,K$ with step size $h=\frac{1}{K}$.  To avoid over-fitting to the single observation, the error perturbation $\boldsymbol{\epsilon}_i$ of the observation must be scaled by $\sqrt{K}$ and consequently the observation covariance matrix $R$ is inflated by $h^{-1}$.  Thus, we set the inflation coefficient $\alpha=h$ and fix $R_k=h^{-1}R$ throughout the EKI iterations.  For the full EKI framework, see Algorithm \ref{alg:EKI}.

\subsection{Measure Transport}
\label{sec:MTMaps}

As previously noted, EKI is often restricted to Bayesian inverse problems with linear-Gaussian structure. We aim to provide more flexible approximations for the distributions underlying the Bayesian problem by incorporating measure transport. That is, when the parameter distribution exhibits significant non-Gaussianity (e.g., skewness, multimodality, or heavy tails), covariance information alone may be insufficient to accurately characterize the posterior distribution represented by the ensemble. By transporting the ensemble into a latent (approximately Gaussian) space, Kalman-updates within this space may introduce less error.

Let \(\mu\) and \(\nu\) be Borel probability measures defined on $\mathbb{R}^d$.  A transport map is a $d$-dimensional measurable transformation 
$T:\mathbb{R}^{d}\rightarrow\mathbb{R}^{d}$ 
that pushes the measure \(\mu\) forward to \(\nu\), denoted as
$\nu = T_{\sharp}\mu$,
where $\sharp$ represents the action of transforming the distribution or probability measure under $T$.  Equivalently, if a random variable \({\bf \tilde{ x}}\sim\mu\), the pushforward condition ensures that
$
{\bf x}=T({\bf \tilde{ x}})\sim\nu.
$

Transport maps act as transformations between probability distributions.  Importantly, they can convert a complex probability distribution into a simpler distribution.  In recent years, these maps have gained increased attention in the uncertainty quantification and Bayesian inference literature as they can be used to represent highly non-Gaussian probability distributions~\cite{ElMoselhy2012, Parno2016, Parno2018, Katzfuss2024}.

A particularly useful parametric tool for learning transport maps is known as a normalizing flow \cite{Papamakarios2021}.
Normalizing flows are diffeomorphic maps, which allow one to map back and forth to the latent space. They provide a numerical framework for measure transport to transform a complicated non-Gaussian distribution into a simple latent distribution, often being a Gaussian distribution.  This practice is commonly referred to as Gaussianization. 
In practice, the flows are constructed through the composition of several simple invertible maps
$
    T = T_L\circ T_{L-1}\circ \cdots \circ T_1,
$
where each component map $T_{\ell}$ for $\ell=1,...,L$ is computationally tractable and differentiable. This composition allows for the evaluation of both the forward map $T$ and the inverse map $T^{-1}$ from the inverse of each component map. 
For invertible maps, the density of the transformed random variable is given in terms of the map and the density of the input random variable by the change-of-variables formula: 
\begin{equation}
    p_{{\bf x}}({\bf x}) = p_{{\bf \tilde{ x}}}(T^{-1}({\bf x}))
\left|
\det
\left(
\nabla T^{-1}({\bf x})
\right)
\right|.
\end{equation}

Building on the exact nonlinear estimation theory developed in \cite{Chipilski2025}, transport maps enable a novel class of Bayesian inverse algorithms that account for non-Gaussian parameter and observation distributions by transforming them into a latent representation amenable to Kalman-based updates.
This structure, allows the use of established EKI algorithms. We will define the general workflow that combines EKI and transport in the next section.

%% file: sections/ECTI.tex
\section{Ensemble Conjugate Transform Inversion (ECTI)}
\label{sec:ECTI}

The central idea of the Ensemble Conjugate Transform Inversion (ECTI) algorithm is to enable a way in which a Kalman-based update can be performed in a latent space that is obtained through an invertible map.  This approach aims to more accurately capture 
the solution of inverse problems under general Gaussian and non-Gaussian distributions while preserving the simplicity of Kalman-based analysis updates. 
In Section \ref{sec:reformulation}, we generalize the state space model under the transport maps and give the respective update equations under ECTI.  Section \ref{sec:opt_trans} describes the construction of the transport maps and how we optimize their parameterization. Finally Section \ref{sec:full_framework} presents the full iterative ECTI framework.

\subsection{Formulating The ECTI Update Steps}
\label{sec:reformulation} 
To allow for a broader class of non-Gaussian distributions that can be represented as nonlinear transformations of Gaussian latent distributions,
we must first redefine the state space model in which the Gaussian condition is relaxed.  That is, let $T_{\theta_k^x}:\mathbb{R}^{m+n} \rightarrow \mathbb{R}^{m+n}$ and $T_{\theta_k^y}:\mathbb{R}^{n} \rightarrow \mathbb{R}^{n}$ denote invertible transport maps for the augmented state and observation spaces, respectively, where $\theta$ represents how the transport maps are parameterized (further discussed in Section \ref{sec:opt_trans}). Recall that we assume $p=n$ so that observation space is fully observed, which matches the defined $H$ in Section \ref{sec:SSM}.  We also note that the state map $T_{\theta_k^x}$ can be decomposed into separate maps for the parameter $T_{\theta_k^u}:\mathbb{R}^{m} \rightarrow \mathbb{R}^{m}$ and the predicted observation components $T_{\theta_k^g}:\mathbb{R}^{n} \rightarrow \mathbb{R}^{n}$ as
\begin{equation}
    T_{\theta^x_k}({\bf \tilde{x}})= T_{\theta^x_k}({\bf \tilde{u}}, {\bf \tilde{g}}) =
\begin{pmatrix}
T_{\theta^u_k}({\bf \tilde{u}})\\
T_{\theta^g_k}({\bf \tilde{g}})
\end{pmatrix},
\label{eq: decomp}
\end{equation}
where ${\bf \tilde{g}}$ is the predicted observations in latent space.  Then, according to~\cite{Chipilski2025} we have $T_{\theta^y_k} = T_{\theta^g_k}$ for observation-space consistency. This observation will be revisited in Section \ref{sec:opt_trans} for its practical implications. We also note that the marginal distributions of ${\bf \tilde{u}}$ and ${\bf \tilde{g}}$ are given to be Gaussian here but ${\bf \tilde{x}}$ is assumed to be approximately Gaussian throughout this work.

We define the latent random variables
\begin{align}
    {\bf \tilde{x}}_k = T_{\theta_k^x}^{-1}({\bf x}_k), \qquad
    {\bf \tilde{y}} = T_{\theta_k^y}^{-1}({\bf y}),
\end{align}
where ${\bf \tilde{x}}_k$ and ${\bf \tilde{y}}$ are assumed to follow approximated Gaussian distributions.  Consequently under approximation, the prior and likelihood in the physical space are given by
\begin{align}
    {\bf x}_k \sim T_{\theta_k^x\sharp} \mathcal{N}({\bf \bar{\tilde{x}}}_k, \tilde{P}^x_k), \qquad
    {\bf y}|{\bf x}_k\sim T_{\theta_k^y\sharp} \mathcal{N}(H{\bf {\tilde{x}}}_k, \tilde{R}),
    \label{eq:phys_distributions}
\end{align}
while the corresponding distributions in latent space are given by
\begin{align}
    {\bf \tilde{x}}_k \sim \mathcal{N}({\bf \bar{\tilde{x}}}_k, \tilde{P}^x_k), \qquad
    {\bf \tilde{y}}|{\bf \tilde{x}}_k \sim  \mathcal{N}({H{\bf \tilde{x}}}_k, \tilde{R}).
    \label{eq:latent_distributions}
\end{align}

With the transport maps defined, we can now derive the ECTI updates, which are a direct result from Chipilski \cite{Chipilski2025}.  The forecast step for ECTI on the ensemble given the added transformations can be written as
\begin{align}
    {\tilde{\bf x}^f_{i,k}} = T_{\theta_k^x}^{-1}({\bf x}_{i,k-1}),
\end{align}
where unlike standard EKI, the forward operator $\mathcal{G}$ is not utilized to recompute the predicted observations at every iteration.  Instead, the forward model is initially evaluated to obtain the predicted observations and subsequently reevaluated only at selected assimilation cycles $k\in\mathcal K_G$, where $\mathcal K_G\subseteq\{1,2,\ldots,K\}$.  This is an algorithmic choice to reduce significant computational expense of the recomputation.  Note, that this may result in the predicted observations not being in the image of $\mathcal{G}$ during all data assimilation cycles, specifically when $\mathcal{G}$ is nonlinear, until recomputation.
Then, defining 
\begin{align}
    &\tilde{X}_k^f = \begin{bmatrix}
        {\bf \tilde{x}}^f_{1,k} & {\bf \tilde{x}}^f_{2,k} & \dots & {\bf \tilde{x}}^f_{N,k}
    \end{bmatrix}, \\
    &\tilde{Z}_k = \begin{bmatrix}
        {\bf \tilde{z}}_{1,k} & {\bf \tilde{z}}_{2,k} & \dots & {\bf \tilde{z}}_{N,k}
    \end{bmatrix} =  \begin{bmatrix}
        H{\bf \tilde{x}}^f_{1,k} & H{\bf \tilde{x}}^f_{2,k} & \dots & H{\bf \tilde{x}}^f_{N,k} \end{bmatrix},
\end{align}
as the augmented state ensemble in latent space and predicted observation ensemble, respectively, we can write the analysis update in latent space as 
\begin{equation}
    {\tilde X}_{k} = {\tilde X}^f_k + K_k (\tilde{Y} - {\tilde Z}_k) \quad \text{where} \quad \tilde{Y} = \begin{bmatrix}
        \tilde{{\bf y}}_1 & \tilde{{\bf y}}_2 & ... & \tilde{{\bf y}}_N
    \end{bmatrix} \in \mathbb{R}^{p \times N},
    \label{eq: ECTI_analysis}
\end{equation}
where $K_k\in \mathbb{R}^{(m+n) \times n}$ is the Kalman Gain in latent space so that $\tilde{{\bf y}}_i = T_{\theta_k^y}^{-1}({\bf y}) + \tilde{\boldsymbol{\epsilon}}_i$ with $\tilde{\boldsymbol{\epsilon}}_i \sim  \mathcal{N}({\bf 0}, \tilde{R}_k)$ where $\tilde{R}_k=h^{-1}\tilde{R}$. This Gaussian distribution represents an approximation to the transformed and inflated observation noise.  In general, the observation map may not preserve the Gaussianity of the original observation noise. Therefore, $\tilde{R}_k$ is estimated by generating a significant number of realizations of perturbed observations with original non-inflated observation noise that has covariance $R$, applying the inverse observation transport map to the perturbed observations, averaging the resulting sample covariances across the ensemble to estimate $\tilde{R}$, and then inflating to obtain an estimated $\tilde{R}_k$.  

By separating the block matrix structure, 
the update for each ensemble member for $i=1,\dots,N$ takes the form 
\begin{equation}
    {\tilde {\bf x}}_{i,k+1} = {\tilde {\bf x}}^f_{i,k} +  P_{\tilde{x}\tilde{z}}(P_{\tilde{z}\tilde{z}}+h^{-1}\tilde{R})^{-1}(\tilde{\bf y}_i - H{\tilde {\bf x}}_{i,k}^f).
    \label{eq: ECTI_analysis_ind_expanded}
\end{equation}

We can apply the definition of $\tilde{\bf y}_i$ to separate the observation perturbation and then apply the statistical property that zero-mean Gaussian distributions are symmetric to change the sign of the noise and apply the observation perturbation to $H{\tilde {\bf x}}_{i,k}$ instead as follows
\begin{equation}
    {\tilde {\bf x}}_{i,k+1} = {\tilde {\bf x}}^f_{i,k} +  P_{\tilde{x}\tilde{z}}(P_{\tilde{z}\tilde{z}}+h^{-1}\tilde{R})^{-1}(T_{\theta_k^y}^{-1}({\bf y}) - (H{\tilde {\bf x}}^f_{i,k} + \tilde{ \boldsymbol{\epsilon}}_i)).
\end{equation}

Using the transport map definitions, we can write the update in the physical space as
\begin{equation}
    {\bf x}_{i,k+1} = T_{\theta_k^x}\left(T_{\theta_k^x}^{-1}({\bf x}_{i,k}^f) +  hP_{\tilde{x}\tilde{z}}(hP_{\tilde{z}\tilde{z}}+\tilde{R})^{-1}(T_{\theta_k^y}^{-1}({\bf y}) - (HT_{\theta_k^x}^{-1}({\bf x}^f_{i,k}) + \tilde{ \boldsymbol{\epsilon}}_i))\right),
    \label{eq: ECTI_analysis_physical_1}
\end{equation}
where an $h$ is factored out of the Kalman Gain term.
In the following subsection we will show how to define the transport maps.

\begin{remark}
    If the transport maps satisfy $T_{\theta_k^x}=T_{\theta_k^y}=I$, then the latent space and physical space are equivalent. Hence, the ECTI framework reduces to the classical EKI framework, provided that the predicted observations are recomputed by evaluating the forward model $\mathcal{G}$ at the current parameter ensemble for each iteration. 
    This means that if the prior and likelihood are already exactly Gaussian, then the transport maps leave the involved distributions unchanged before applying a Kalman-based update.  Thus, EKI can be recovered as a special case of ECTI. This has in general been shown for Kalman-based algorithms under this transport map formulation \cite{Chipilski2025}.
\end{remark}

\subsection{Constructing The Transport Maps}
\label{sec:opt_trans}

The formulation given in Section \ref{sec:reformulation} assumes the existence of invertible transport maps such that prior and observation space variables can be transformed into their approximately Gaussian latent representations. In this section, we now detail how these maps are chosen in practice for the ECTI framework.

Rather than choosing maps from specifically structured distributions, as previously done in  the literature \cite{Fletcher2023,Zhou2011}, we consider general maps $T_{\theta_k^x}$ and $T_{\theta_k^y}$ where $\theta_k^x \in \mathbb{R}^{d_x}$ and $\theta_k^y \in \mathbb{R}^{d_y}$ 
parameterize the transport maps, where $d_x$ and $d_y$ are the number of weights and biases associated with each of the transport maps. These parameterizations could represent spline coefficients, neural network weights, or other given finite-dimensional representations. The task is to choose, under some criterion, an optimal 
${\theta_k^x}^*$ and ${\theta_k^y}^*$ at a given $k$-th data assimilation cycle such that the transport functions are able to map the physical state and observations into latent space that has an underlying approximately Gaussian distribution.  Define $\pi({\bf x}_k)$ as the true prior distribution and $\pi({\bf x}_k|{\bf y})$ as the true likelihood distribution in physical space. In practice, we choose the parameters to satisfy the approximate pushforward constraint as follows:
\begin{align}
{\theta_k^x}^* &= 
\arg\min_{\theta_k^x}
D\!\left(
T_{\theta_k^x\sharp}\mathcal{N}({\bf \bar{\tilde{x}}}_k, \tilde{P}^x_k),\,
\pi({\bf x}_k)
\right),
\label{eq:transport_opt_x} \\
{\theta_k^y}^* &= 
\arg\min_{\theta_k^y}
D\!\left(
T_{\theta_k^y\sharp}\mathcal{N}(H{\bf \tilde{x}}_k, \tilde{R}_k),\,
\pi({\bf y}|{\bf x}_k)
\right),
\label{eq:transport_opt_y}
\end{align}
where $D(\cdot,\cdot)$ is a distance metric between probability distributions. In practice, the distributions are generally not available in analytical form. Instead, we often have access to finite ensembles of samples drawn from the underlying distributions, which can provide a representative approximating of the distributions. The optimization problems in \eqref{eq:transport_opt_x} and \eqref{eq:transport_opt_y} are often solved via gradient-based optimization methods, such as stochastic gradient descent, under the differentiability and computational tractability assumptions on the transport maps.
Recall from Section \ref{sec:reformulation} that $T_{\theta^y_k} = T_{\theta^g_k}$ and the decomposition of $T_{\theta^x_k}$ as given in \eqref{eq: decomp}.  Together, this gives that if we solve for ${\theta_k^x}^*$, then we also obtain ${\theta_k^y}^*$. Therefore, we only need to solve \eqref{eq:transport_opt_x}.

  The chosen Gaussianization strategy can be dependent on the dimension of the state space.  For one-dimensional inverse problem setups, one option is to utilize a rank-based transformation.  The benefit to this method is that an explicit parameterization under \eqref{eq:transport_opt_x} and \eqref{eq:transport_opt_y} is not required, thereby reducing computational cost while providing an exact transformation to the latent Gaussian space.

However, higher dimensional inverse problems require a parameterization under \eqref{eq:transport_opt_x} and \eqref{eq:transport_opt_y} to accurately approximate the needed Gaussian distribution.  This can be accomplished through suitable transport maps, such as those constructed through normalizing flows.  For our work, we utilize two different flow types with coupling layers: neural spline flow \cite{Durkan2019} and Real-valued Non-volume Preserving (RealNVP) flow \cite{Dinh2017}.  Neural spline flows learn monotonic rational-linear or rational-quadratic splines to optimize the transformation, whereas RealNVP learns simple affine linear transformation functions.  Neural spline flows, for this reason, have greater flexibility for nonlinear transformation approximation, yet are accompanied with a more expensive computational cost.  When each architecture is employed is detailed in the numerical examples in Section \ref{sec:NumericalExamples}.

\subsection{Iterative Algorithm}
\label{sec:full_framework}

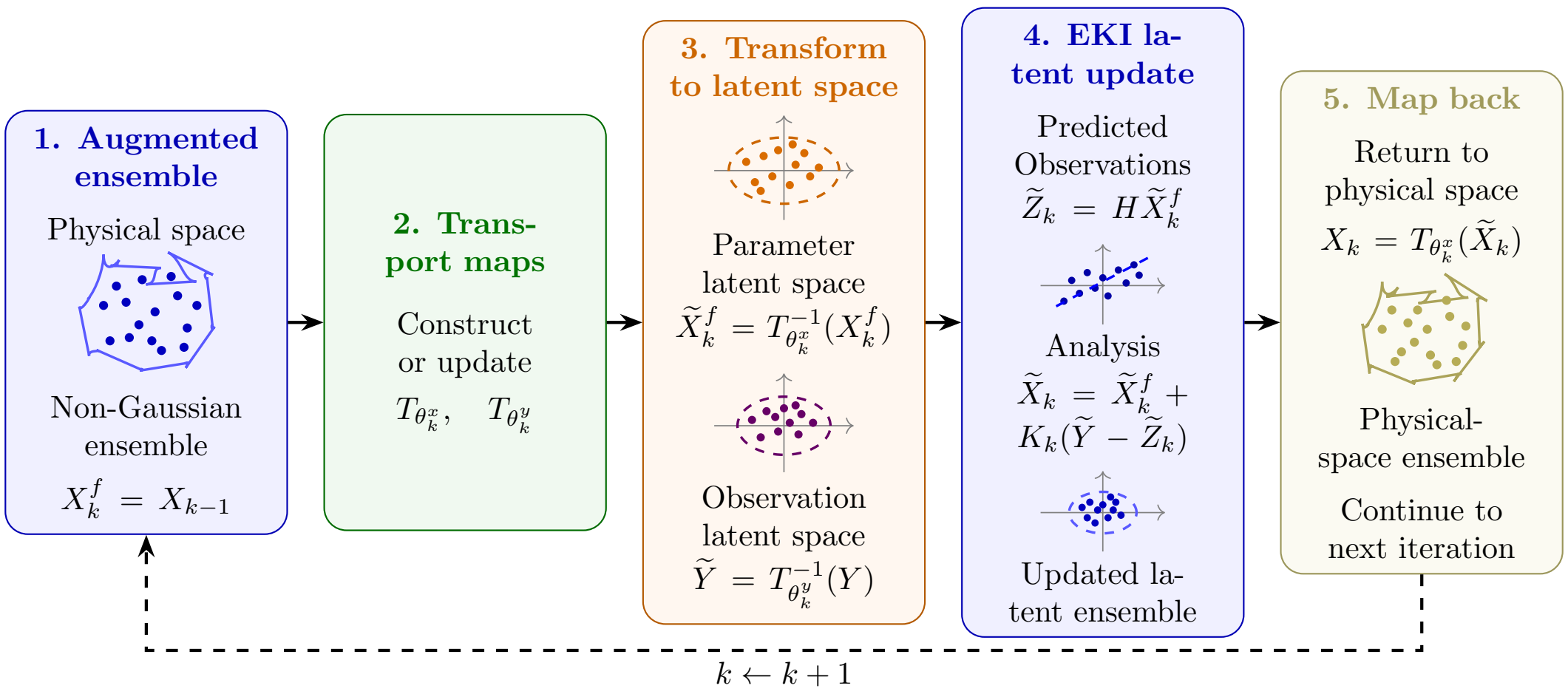
\begin{figure*}[htbp]
\centering
\begin{tikzpicture}[
    scale=0.8,
    transform shape,
    font=\small,
    stage/.style={
        draw=#1!70!black,
        fill=#1!6,
        rounded corners=2mm,
        minimum width=3.05cm,
        minimum height=4.65cm,
        text width=2.8cm,
        align=center,
        inner sep=5pt
    },
    arrow/.style={
        -{Stealth[length=2mm]},
        thick
    }
]


\node[stage=blue] (s1) {
    {\bfseries\color{blue!70!black}1. Augmented ensemble}\\[5pt]
    Physical space\\[3pt]
    \begin{tikzpicture}[scale=0.72]
        \draw[blue!65, thick, rounded corners=8pt]
            plot[smooth cycle, tension=0.8]
            coordinates {
                (-1.0,-0.2) (-0.7,0.6) (-0.2,0.8)
                (0.35,0.55) (0.65,0.85) (0.95,0.25)
                (0.8,-0.45) (0.25,-0.75) (-0.45,-0.65)
            };
        \foreach \x/\y in {
            -0.7/0.2,-0.5/0.5,-0.3/-0.3,
            -0.1/0.6,0.1/0.1,0.2/-0.5,
            0.45/0.35,0.6/-0.15,0.75/0.2,
            -0.6/-0.35,0.35/0.65,-0.15/-0.1,
            0.55/-0.45,-0.35/0.25,0.05/-0.35
        } {
            \fill[blue!75!black] (\x,\y) circle (2pt);
        }
    \end{tikzpicture}\\[3pt]
    Non-Gaussian ensemble\\[5pt]
    $\displaystyle X^f_k=X_{k-1}$
};


\node[stage=green!60!black, right=4mm of s1] (s2) {
    {\bfseries\color{green!45!black}2. Transport maps}\\[8pt]
    Construct or update\\[3pt]
    $\displaystyle T_{\theta_k^x},\quad T_{\theta_k^y}$\\[8pt]
};


\node[stage=orange, right=4mm of s2] (s3) {
    {\bfseries\color{orange!80!black}3. Transform to latent space}\\[3pt]
    \begin{tikzpicture}[scale=0.65]
        \draw[gray,->] (-1.2,0)--(1.2,0);
        \draw[gray,->] (0,-0.85)--(0,0.95);
        \draw[orange!80!black,dashed,thick]
            (0,0) ellipse (0.95 and 0.57);
        \foreach \x/\y in {
            -0.65/0.15,-0.5/-0.2,-0.35/0.25,
            -0.2/-0.1,-0.1/0.35,0.1/-0.25,
            0.2/0.1,0.35/0.3,0.45/-0.1,
            0.6/0.05,-0.4/-0.35,0.15/0.45
        } {
            \fill[orange!85!black] (\x,\y) circle (2pt);
        }
    \end{tikzpicture}\\[-1pt]
    Parameter latent space\\[2pt]
    $\displaystyle\widetilde X_k^f=T_{\theta_k^x}^{-1}(X_k^f)$\\[5pt]
    \begin{tikzpicture}[scale=0.65]
        \draw[gray,->] (-1.2,0)--(1.2,0);
        \draw[gray,->] (0,-0.8)--(0,0.9);
        \draw[violet!80!black,dashed,thick]
            (0,0) ellipse (0.8 and 0.5);
        \foreach \x/\y in {
            -0.55/0.1,-0.4/-0.2,-0.3/0.25,
            -0.1/-0.1,0/0.3,0.1/0.05,
            0.25/-0.15,0.3/0.2,0.5/0.05,
            -0.15/0.15,0.2/0.35
        } {
            \fill[violet!80!black] (\x,\y) circle (2pt);
        }
    \end{tikzpicture}\\[-1pt]
    Observation latent space\\[2pt]
    $\displaystyle\widetilde Y=T_{\theta_k^y}^{-1}(Y)$
};


\node[stage=blue, right=4mm of s3] (s4) {
    {\bfseries\color{blue!70!black}4. EKI latent update}\\[5pt]
    Predicted Observations\\[2pt]
    $\displaystyle\widetilde Z_k=H\widetilde X_k^f$\\[4pt]
    \begin{tikzpicture}[scale=0.58]
        \draw[gray,->] (-1.2,0)--(1.2,0);
        \draw[gray,->] (0,-0.75)--(0,0.8);
        \foreach \x/\y in {
            -0.75/-0.3,-0.6/0.1,-0.45/-0.15,
            -0.3/0.25,-0.15/-0.05,0/0.15,
            0.1/-0.2,0.3/0.3,0.45/0.05,
            0.6/0.4,0.7/0.2
        } {
            \fill[blue!65!black] (\x,\y) circle (2pt);
        }
        \draw[blue,dashed,thick] (-0.9,-0.4)--(0.9,0.55);
    \end{tikzpicture}\\[-2pt]
    Analysis\\[3pt]
    $\displaystyle
    \widetilde X_{k}
    =\widetilde X_k^f+
    K_k(\widetilde Y-\widetilde Z_k)$\\[4pt]
    \begin{tikzpicture}[scale=0.58]
        \draw[gray,->] (-1.2,0)--(1.2,0);
        \draw[gray,->] (0,-0.75)--(0,0.8);
        \draw[blue!65,dashed,thick]
            (0,0) ellipse (0.65 and 0.4);
        \foreach \x/\y in {
            -0.4/0.1,-0.3/-0.1,-0.25/0.2,
            -0.15/-0.2,-0.1/0.05,0/0.15,
            0.1/-0.1,0.2/0.05,0.25/0.2,
            0.35/-0.05,0.15/0.3
        } {
            \fill[blue!75!black] (\x,\y) circle (2pt);
        }
    \end{tikzpicture}\\[-2pt]
    Updated latent ensemble
};


\node[stage=yellow!75!black, right=4mm of s4] (s5) {
    {\bfseries\color{yellow!55!black}5. Map back}\\[5pt]
    Return to physical space\\[4pt]
    $\displaystyle X_{k}=T_{\theta_k^x}(\widetilde X_{k})$\\[5pt]
    \begin{tikzpicture}[scale=0.72]
        \draw[yellow!60!black, thick, rounded corners=8pt]
            plot[smooth cycle, tension=0.8]
            coordinates {
                (-0.9,-0.2) (-0.65,0.45) (-0.2,0.65)
                (0.3,0.55) (0.65,0.75) (0.85,0.2)
                (0.7,-0.4) (0.2,-0.65) (-0.5,-0.6)
            };
        \foreach \x/\y in {
            -0.65/0.1,-0.5/0.4,-0.35/-0.25,
            -0.1/0.4,0.05/0.1,0.2/-0.45,
            0.4/0.3,0.6/-0.15,0.65/0.15,
            -0.45/-0.4,0.35/0.55,-0.15/-0.1,
            0.5/-0.4,-0.25/0.2,0.1/-0.3
        } {
            \fill[yellow!65!black] (\x,\y) circle (2pt);
        }
    \end{tikzpicture}\\[3pt]
    Physical-space ensemble\\[5pt]
    Continue to next iteration
};


\draw[-{Stealth[length=2mm]}, thick] (s1.east)--(s2.west);
\draw[-{Stealth[length=2mm]}, thick] (s2.east)--(s3.west);
\draw[-{Stealth[length=2mm]}, thick] (s3.east)--(s4.west);
\draw[-{Stealth[length=2mm]}, thick] (s4.east)--(s5.west);


\draw[thick,dashed,-{Stealth[length=2mm]}]
    (s5.south) -- ++(0,-0.85)
    -| ($(s1.south)+(0,-0.55)$)
    -- (s1.south);

\node[fill=white,inner sep=2pt]
    at ($(s3.south)+(0,-0.55)$)
    {$k\leftarrow k+1$};

\end{tikzpicture}

\caption{Schematic of one ECTI iteration. The physical-space
ensemble is transformed to latent Gaussian space, updated
using the EKI analysis, and mapped back to physical space.}
\label{fig:ecti_diagram}
\vspace{-0.5cm}
\end{figure*}

With the transport maps determined and the latent space updates derived, the complete iterative ECTI framework can now be illustrated.  At each iteration, the state and observation ensembles are first approximately Gaussianized using an invertible transport map, the Kalman-based updates are carried out in the latent Gaussian space, and then the updated ensemble can be mapped back into the physical space.  Below, in Algorithm \ref{alg:ECTI}, we present the full iterative ECTI algorithm in greater detail.  We have also visualized the algorithm in Figure \ref{fig:ecti_diagram}.

Compared with the classical EKI algorithm, the only additional computational expense is from the construction and evaluation of the transport maps and their inverses.  This is further reason to construct computationally inexpensive maps.

An important practical consideration is the extent to which the transport maps should be updated between iterations.  After the ensembles are updated, the accuracy of the maps to the latent Gaussian space may diminish.  Consequently, periodic refinement of the transport maps can help maintain an effective Gaussian latent space. Completely retraining the maps at every iteration, however, can be computationally expensive and may be unnecessary for slowly time-varying transport maps. Thus, some strategies to reduce computational costs are to retrain the maps at a select number of iterations or to initialize the map optimization from previously computed maps.

\begin{algorithm}[]
\caption{Ensemble Conjugate Transport Inversion (ECTI)}
\label{alg:ECTI}
\begin{algorithmic}[1]

\small

\Require
Initial ensemble
$ X_0=
\{{\bf x}_{i,0}\}_{i=1}^{N}$,
observation ${\bf y}$, forward operator $\mathcal{G}$
observation covariance $R$,
observation operator $H = \begin{bmatrix}0 & I\end{bmatrix}$,  and 
final iteration $K$ with $h=\frac{1}{K}.$

\State Compute
${\bf x}_{i,0}
= \begin{bmatrix}
    {\bf u}_{i,{0}} \\
    \mathcal{G}({\bf u}_{i,{0}})
\end{bmatrix}, \qquad i=1,...,N.$

\For{$k=1,\ldots,K$}

\State \textbf{Forecast Step}

\If{$k \in \mathcal{K}_G$}
    \State Compute ${\bf x}^f_{i,k}
= \begin{bmatrix}
    {\bf u}_{i,{k-1}} \\
    \mathcal{G}({\bf u}_{i,{k-1}})
\end{bmatrix}, \qquad i=1,...,N.$
\Else
    \State Set
${\bf x}_{i,k}^{f}
= {\bf x}_{i,{k-1}}, \qquad i=1,...,N.$
\EndIf

\State \textbf{Transport Maps}

\State Solve $\theta_k^x$ (if necessary) to determine the transport map $T_{\theta_k^x}$ and implicitly obtain $\theta_k^y$ for $T_{\theta_k^y}$.


\State Map the ensembles in physical space to the latent Gaussian space:

$\tilde{\bf x}^f_{i,k} = T_{{\theta}_k^x}^{-1}({\bf x}^f_{i,k}), \qquad \tilde{\bf y}_i = T_{{\theta}_k^y}^{-1}({\bf y}_i) \qquad i=1,...,N .$

\State Compute predicted observations:
$
\tilde{\bf z}_{i,k}
=
H\tilde{\bf x}_{i,k}^{f},
\qquad
i=1,\ldots,N.
$
\State Compute ensemble means:
$
\bar{\tilde{{\bf x}}}_k
=
\frac1N
\sum_{i=1}^{N}
\tilde{{\bf x}}_{i,k}^{f},
\qquad
\bar{\tilde{{\bf z}}}_k
=
\frac1N
\sum_{i=1}^{N}
{\tilde{{\bf z}}}_{i,k}.
$

\State Compute sample covariances:

$
P_{\tilde{x}\tilde{z}} = \frac{1}{N-1} \sum_{i=1}^{N} ({\tilde{{\bf x}}}_{i,k}^f - \bar{{\tilde{{\bf x}}}}_k)({\tilde{{\bf z}}}_{i,k} - {\bar{\tilde{{\bf z}}}}_k)^T,\qquad
P_{\tilde{z} \tilde{z}} = \frac{1}{N-1} \sum_{i=1}^{N} ({\tilde{{\bf z}}}_{i,k} - {\bar{\tilde{{\bf z}}}}_k)({\tilde{{\bf z}}}_{i,k} - {\bar{\tilde{{\bf z}}}}_k)^T.
$

\State Generate perturbed observations:
$\tilde{\bf y}_i
=
\tilde{\bf y}
+
\tilde{\boldsymbol{\epsilon}}_i,
\qquad
\tilde{\boldsymbol{\epsilon}}_i
\sim
\mathcal  N
\left(
{\bf 0},
h^{-1} \cdot \tilde{R}
\right).$

\State Compute Kalman gain:
$
K_k
=
P_{\tilde{x}\tilde{z}}
\left(P_{\tilde{z}\tilde{z}}+h^{-1}\tilde{R}\right)^{-1}.
$

\State \textbf{Analysis Step}
\State Compute: $
\tilde{\bf x}_{i,k}
=
\tilde{\bf x}_{i,k}^{f}
+
K_k
(\tilde{\bf y}_i-H{\tilde{\bf x}}_{i,k}),
\qquad
i=1,\ldots,N.
$

\State \textbf{Transport Maps}

\State Return the ensemble to physical space:

${\bf x}_{i,k} = T_{{\theta}_k^x}(\tilde{\bf x}_{i,k}), \qquad {\bf y}_i = T_{{\theta}_k^y}(\tilde{\bf y}_i) \qquad i=1,...,N.$

\EndFor

\State \Return $X_{K}$

\end{algorithmic}
\end{algorithm}

%% file: sections/analysis.tex
\section{Analysis}
\label{sec:Analysis}

In this section, we establish theory of the proposed iterative ECTI algorithm.  While previous sections have presented the algorithm in the discrete setting, here, it is more natural to study in a continuous context.  Similar continuous-time formulations have proven helpful for analyzing the classical EKI algorithm \cite{Schillings2016,Schillings2017}.  We first derive the continuous-in-time limit that corresponds to the ECTI analysis update equation in Section \ref{sec:cont_time_limit}.  We are interested in the noise-free case so let $\tilde{ \boldsymbol{\epsilon}}_i=0 \quad \forall i=1,...,N$ to derive the limit.  Using the derived limit, Section \ref{sec: existence_and_uniqueness} establishes the conditions under which existence and uniqueness of ECTI solutions are guaranteed locally and globally, where $\mathcal K_G$ is assumed to be the empty set.  Finally, Section \ref{sec: convergence} investigates convergence properties.

\subsection{Deriving The Continuous-Time Limit: Expansion over a perturbation in ${\bf x}$}
\label{sec:cont_time_limit}

We first derive the continuous-time limit of the ECTI update equation presented in \eqref{eq: ECTI_analysis_physical_1}.  Assuming that the forward operator is not utilized to update the predicted observations at this update step, we apply the forecast step, omitting the superscript $f$, and derive the limit for the $i$-th individual ensemble member update for $i=1,...,N$ takes the form 
\begin{equation}
    {\bf x}_{i,k+1} = T_{\theta_k^x}\left(T_{\theta_k^x}^{-1}({\bf x}_{i,k}) +  hP_{\tilde{x}\tilde{z}}(hP_{\tilde{z}\tilde{z}}+\tilde{R})^{-1}(T_{\theta_k^y}^{-1}({\bf y}) - HT_{\theta_k^x}^{-1}({\bf x}_{i,k}))\right).
    \label{eq: ECTI_analysis_physical}
\end{equation}

Notice that the right side is evaluating the function $T_{\theta_k^x}$ at $T_{\theta_k^x}^{-1}({\bf x}_{i,k})$ with an added perturbation where the size of the perturbation is controlled by the pseudo-time step $h$.  For this reason, we can apply a Taylor expansion to the right side achieving
\begin{equation}
    \begin{split}
        &{\bf x}_{i,k+1} = T_{\theta_k^x}(T_{\theta_k^x}^{-1}({\bf x}_{i,k})) \\ &+ DT_{\theta_k^x}(T_{\theta_k^x}^{-1}({\bf x}_{i,k}))\cdot hP_{\tilde{x}\tilde{z}}(hP_{\tilde{z}\tilde{z}}+\tilde{R})^{-1}(T_{\theta_k^y}^{-1}({\bf y}) - HT_{\theta_k^x}^{-1}({\bf x}_{i,k})) + O(h^2).
    \end{split}
\end{equation}

Simplifying and highlighting that the perturbation size is based on $h$ yields
\begin{equation}
        {\bf x}_{i,k+1} = {\bf x}_{i,k} + h DT_{\theta_k^x}(T_{\theta_k^x}^{-1}({\bf x}_{i,k}))\cdot P_{\tilde{x}\tilde{z}}(hP_{\tilde{z}\tilde{z}}+\tilde{R})^{-1}(T_{\theta_k^y}^{-1}({\bf y}) - HT_{\theta_k^x}^{-1}({\bf x}_{i,k}) ) + O(h^2).
\end{equation}

With this simplification, we now have the physical state at the current pseudo-time step and an expression to determine the change in the physical state between two pseudo-time steps.  We now aim to formulate the continuous-in-time ODE in physical space by reorganizing the expression and dividing through by $h$ giving
\begin{equation}
    \frac{{\bf x}_{i,k+1} - {\bf x}_{i,k}}{h} = DT_{\theta_k^x}(T_{\theta_k^x}^{-1}({\bf x}_{i,k}))\cdot P_{\tilde{x}\tilde{z}}(hP_{\tilde{z}\tilde{z}}+\tilde{R})^{-1}(T_{\theta_k^y}^{-1}({\bf y}) - HT_{\theta_k^x}^{-1}({\bf x}_{i,k})) + O(h).
\end{equation}

Finally, taking the limit as $h\rightarrow 0$ causes the discrete sequence of ${\bf x}_{i,k}$ to become a continuous trajectory ${\bf x}_{i}(t)$ and yields the continuous-in-time ODE for each of the $i$-th ensemble member in the physical space 
\begin{align}
    \frac{d{\bf x}_{i}(t)}{dt} &= DT_{\theta^x(t)}(T_{\theta^x(t)}^{-1}({\bf x}_{i}))\cdot P_{\tilde{x}\tilde{z}}\tilde{R}^{-1}(T_{\theta^y(t)}^{-1}({\bf y}) - HT_{\theta^x(t)}^{-1}({\bf x}_{i}) ),
    \label{cont_time_ODE}
\end{align}
where discrete transport map $T_{\theta_k^x}$ is now replaced with continuous transport map $T_{\theta^x(t)}$ and likewise with $T_{\theta_k^y}$ being replaced by $T_{\theta^y(t)}$.

\subsubsection{Time-Invariant Transport Maps}
\label{sec: fixed_maps}

While the previous derivation does give insight into the dynamics underlying the ECTI update, it is not the simplest representation for theoretical analysis, given the directional derivative term.  Therefore, we wish to rewrite the continuous-in-time ODE system in the latent space remaining under the condition that no recomputation of $\mathcal{G}$ occurs for the local time interval.  Specifically, we demonstrate a special case where the transport maps are fixed in time ($T_{\theta^x(t)} = T_{\theta^x}$ and $T_{\theta^y(t)} = T_{\theta^y}$ are constant for all $t\in[0,T]$ where $T>0$ denotes a finite time).

Recall our earlier definition where $T_{\theta^x}^{-1}({\bf x}_{i}) = \tilde{\bf x}_{i}$.  We can first apply the transformation and its inverse to the left hand side such that
\begin{align}
    \frac{dT_{\theta^x}(T_{\theta^x}^{-1}({\bf x}_{i}))}{dt} &= DT_{\theta^x}(T_{\theta^x}^{-1}({\bf x}_{i}))\cdot P_{\tilde{x}\tilde{z}}\tilde{R}^{-1}(T_{\theta^y}^{-1}({\bf y}) - HT_{\theta^x}^{-1}({\bf x}_{i}) ).
\end{align}

Then we can apply a change of variables as follows:
\begin{align}
    \frac{dT_{\theta^x}(\tilde{\bf x}_{i})}{dt} &= DT_{\theta^x}(\tilde{\bf x}_{i})\cdot P_{\tilde{x}\tilde{z}}\tilde{R}^{-1}(T_{\theta^y}^{-1}({\bf y}) - H\tilde{\bf x}_{i} ).
\end{align}

Due to the time invariance of the map, we are able to consider a chain rule decomposition of the left side giving 
\begin{align}
    DT_{\theta^x}(\tilde{\bf x}_{i}) \frac{d\tilde{\bf x}_{i}}{dt} &= DT_{\theta^x}(\tilde{\bf x}_{i})\cdot P_{\tilde{x}\tilde{z}}\tilde{R}^{-1}(T_{\theta^y}^{-1}({\bf y}) - H\tilde{\bf x}_{i} ).
\end{align}

We are now able to cancel the directional derivative terms yielding 
\begin{align}
     \frac{d\tilde{\bf x}_{i}}{dt} &= P_{\tilde{x}\tilde{z}}\tilde{R}^{-1}(T_{\theta^y}^{-1}({\bf y}) - H\tilde{\bf x}_{i} ).
\end{align}

This gives the continuous-in-time ODE for each of the $i$-th ensemble members in latent space under the special case where the transport maps are time independent and is in the exact form as the noise-free continuous-in-time ODE for EKI in \cite{Schillings2016}, when no recomputation under $\mathcal{G}$ is required, which shows global existence and uniqueness as well as convergence in the sense of ensemble collapse for the noise-free case.  Thus, in this special time independent map case, these properties hold for ECTI in the latent space.  Provided that we consider a class of invertible, sufficiently differentiable transport maps, the global existence and uniqueness properties from \cite{Schillings2016} carry over to physical space, and due to the continuity of the map, physical space ensemble collapse in this setting is implied.  However, the convergence rate in physical space is not guaranteed, in general, to match that of latent space due to its dependence upon the specific transport map properties.

\begin{remark}
    While this derivation holds for the case where $\mathcal{G}(\mathbf{u})$ is not recomputed over the local time step, the action of recomputing this term would inherently change the formulation of the continuous-in-time ODE and the analytical proofs to follow.  For this present study, we do not consider the effects of $\mathcal{G}$ within the update, but this is a worthwhile future direction to explore.
\end{remark}

\subsection{Existence \& Uniqueness}
\label{sec: existence_and_uniqueness}
While the preceding case establishes existence and uniqueness for time independent maps, we now extend the analysis to time dependent transport maps that evolve with the ensemble distribution in physical space.  Therefore, we first demonstrate when local in time existence and uniqueness of ECTI solutions are guaranteed and then extend this result globally in time.  For these proofs, recall that we define a separable Hilbert space $\mathcal{X}$ to represent the state space and $\mathcal{Y}$ as a separable Hilbert space representing observation space.
Additionally, recall that we are interested in the case where no recomputation of the predicted observations under $\mathcal{G}$ is required.

\begin{theorem}
    [Local Existence \& Uniqueness of ECTI Solution] Let ${\bf x}_{i}(0) \in \mathcal{X}$ for $i=1,2,...,N$ and $\mathcal{X}_0 = \text{span}\{ {\bf x}_i(0)\}_{i=1}^{N}$.  Let $T_{\theta^x(t)}({\bf x})$ be an invertible function in $C^2(\mathcal{X}_0)$ where the Jacobian $J_{\theta^x}({\bf x}):=DT_{\theta^x(t)}({\bf x})$ is non-singular.  Additionally, let $\text{im}({T^{-1}_{\theta^x(t)}}({\bf x})) \in \mathcal{X}_0$. Let ${\bf x}^{true} \in \mathcal{X}$ where ${\bf y}=H{\bf x}^{true}$ and let $T_{\theta^y(t)}({\bf y})$ be an invertible function that by subspace inheritance is in $C^2(\mathcal{Y}|\mathcal{X}_0)$. Assume further that $\theta^x(t)$ and $\theta^y(t)$ is continuous in time.  Then, it holds that there exists a unique local solution ${\bf x}_{i}(t) \in C([0,T];\mathcal{X}_0])$.  
\end{theorem}

\begin{proof}
    Recall \eqref{cont_time_ODE} and let $\tilde{ \boldsymbol{\epsilon}}_i=0 \; \forall i$, yielding
    \begin{align}
    \frac{d{\bf x}_{i}(t)}{dt} &= DT_{\theta^x(t)}(T_{\theta^x(t)}^{-1}({\bf x}_{i}))\cdot P_{\tilde{x}\tilde{z}}\tilde{R}^{-1}(T_{\theta^y(t)}^{-1}({\bf y}) - (HT_{\theta^x(t)}^{-1}({\bf x}_{i}))).
\label{cont_time_ODE_noisefree}
    \end{align}
    
To show local existence and uniqueness, it is sufficient to show that the right hand side of \eqref{cont_time_ODE_noisefree} is locally Lipschitz in ${\bf x}$ on $\mathcal{X}_0$.

By hypothesis, $T_{\theta^x(t)}({\bf x}) \in C^2(\mathcal{X}_0)$ and invertible.  Consequently, $DT_{\theta^x(t)}$ is continuously differentiable with respect to {\bf x},
and thereby, $T_{\theta^x(t)}({\bf x})$ and its directional derivative are locally Lipschitz continuous in ${\bf x}$.  Furthermore, the assumption that the Jacobian $J_{\theta^x}({\bf x})$ is non-singular and given that the inverse $T_{\theta^x(t)}^{-1}({\bf x})$ exists, the Inverse Function Theorem guarantees that $T_{\theta^x(t)}^{-1}({\bf x})$ must also be locally Lipschitz in ${\bf x}$.  Since the composition of locally Lipschitz functions is also locally Lipschitz, $DT_{\theta^x(t)}(T_{\theta^x(t)}^{-1}({\bf x}_i))$ is locally Lipschitz on $\mathcal{X}_0$.

Next, $P_{\tilde{x}\tilde{z}}$ is locally Lipschitz in ${\bf x}$ as  $T_{\theta^x(t)}^{-1}({\bf x})$ is Lipschitz continuous, $H$ is a linear bounded operator, and Lipschitz continuity is preserved under the Kronecker product and subtractions involved in $P_{\tilde{x}\tilde{z}}$.

Since $T_{\theta^y(t)}({\bf y}) \in C^2(\mathcal{Y}|\mathcal{X}_0)$, it is continuously differentiable and invertible, its derivative is bounded on $\mathcal{Y}|\mathcal{X}_0$ and therefore is locally Lipschitz.  Since $H$ and $\tilde{R}^{-1}$ are linear bounded operators, Lipschitz continuity is preserved under matrix operations resulting in $\tilde{R}^{-1}(T_{\theta^y(t)}^{-1}({\bf y}) - (HT_{\theta^x(t)}^{-1}({\bf x}_{i})))$ being locally Lipschitz in ${\bf x}$.

Finally, note that the right hand side of \eqref{cont_time_ODE_noisefree} is a product of locally Lipschitz functions and therefore is locally Lipschitz in ${\bf x}$ mapping $\mathcal{X}_0$ to $\mathcal{X}_0$, since $\text{im}({T^{-1}_{\theta^x(t)}}({\bf x})) \in \mathcal{X}_0$.  Under the Picard-Lindelöf Theorem, there exists a unique solution ${\bf x}_i(t)$ locally in $C([0,T];\mathcal{X}_0])$ for some $T>0$.
\end{proof}

While the given conditions were enough to provide local in time existence and uniqueness, demonstrating these properties for global solution is considerably more challenging in the physical state space and requires further assumptions.  In particular, local regularity alone does not guarantee that the solution remains bounded or the required regularity is maintained over extended time intervals.  Therefore, we take \eqref{cont_time_ODE_noisefree} and translate it into the latent space.  Unlike the special case presented in Section \ref{sec:cont_time_limit}, we are considering that the transport maps are time dependent.  If we differentiate ${\bf x}_{i} = T_{\theta^x(t)}(\tilde{\bf x}_{i})$ with respect to $t$, we have
\begin{equation}
    \frac{d{\bf x}_{i}}{dt} = \frac{ \partial T_{\theta^x(t)}}{\partial t} (\tilde{\bf x}_i)  + D_{\tilde {x}}T_{\theta^x(t)}(\tilde{\bf x}_{i}) \frac{d \tilde{\bf x}_{i}}{dt},
\end{equation}

\noindent which then can be substituted for the left-hand side of Equation \eqref{cont_time_ODE_noisefree}.  For the right hand side, we apply the transport maps in ${\bf x}$ obtaining
\begin{equation}
    \frac{ \partial T_{\theta^x(t)}}{\partial t} (\tilde{\bf x}_i) + D_{\tilde {x}}T_{\theta^x(t)}(\tilde{\bf x}_{i}) \frac{d \tilde{\bf x}_{i}}{dt} = D_{\tilde {x}}T_{\theta^x(t)}(\tilde{\bf x}_{i})\cdot P_{\tilde{x}\tilde{z}}\tilde{R}^{-1}(T_{\theta^y(t)}^{-1}({\bf y}) - H\tilde{\bf x}_{i})).
\end{equation}

Assuming that $DT_{\theta^x(t)}$ is invertible, we can rewrite the expression as 
\begin{equation}
    \frac{d \tilde{\bf x}_{i}}{dt} =  P_{\tilde{x}\tilde{z}}\tilde{R}^{-1}(T_{\theta^y(t)}^{-1}({\bf y}) - H\tilde{\bf x}_{i})) - D_{\tilde {x}}^{-1}T_{\theta^x(t)}(\tilde{\bf x}_{i})\frac{ \partial T_{\theta^x(t)}}{\partial t} (\tilde{\bf x}_i).
    \label{cont_time_ODE_noisefree_latent}
\end{equation}

With the continuous-in-time limit ODE written in latent space given time-dependent transport maps and no noise, we now present the proof of global existence and uniqueness of ECTI solutions.

\begin{theorem}
    [Global Existence \& Uniqueness of ECTI Solution]
    Under the assumptions of the Local Existence \& Uniqueness of ECTI Solution Theorem, let $\tilde{\mathcal{U}}_N=\{ \tilde{{\bf u}}_1, {\tilde{{\bf u}}}_2, ..., {\tilde{{\bf u}}}_N\}$ denote the finite ensemble of parameters in latent space.  For each $\tilde{{\bf u}}_i \in \tilde{\mathcal{U}}_N$, assume that there exists a fixed, bounded nonempty reference set $\mathcal{A}_{\tilde{x}_i}\subset \tilde{\mathcal{X}}$ where there exists $\lambda > 0$ and $c\geq0$ such that
    \begin{equation}
        \frac{d}{dt} \text{dist} (\tilde{{\bf x}}_i(t),\mathcal{A}_{\tilde{x}_i}) \leq - \lambda \text{dist} (\tilde{{\bf x}}_i(t),\mathcal{A}_{\tilde{x}_i}) + c.
        \label{eq: dist_cond}
    \end{equation}
    We define some $r\geq \frac{c}{\lambda}$ such that we have the subset $\tilde{\mathcal{X}}_0^*\subset \tilde{\mathcal{X}}_0$ where $\tilde{\mathcal{X}}_0^* = \{ \tilde{{\bf x}}_i(t) \in \tilde{\mathcal{X}}_0: \text{dist} (\tilde{{\bf x}}_i(t),\mathcal{A}_{\tilde{x}_i})\leq r\}$.  Let ${ {\bf x}} = T_{\theta^x(t)}(\tilde{{{\bf x}}})$ and let $D_{\tilde {x}}T_{\theta^x(t)}(\tilde{{\bf x}}_{i})$ be an invertible function for all $\tilde{ {\bf x}}$ and  $t$. Additionally, let $T_{\theta^x(t)}$ be jointly $C^2$ for all $\tilde{ {\bf x}}$ and  $t$.  Define
    \begin{equation}
        f(t,\tilde{{{\bf x}}}) = P_{\tilde{x}\tilde{z}}\tilde{R}^{-1}(T_{\theta_k^y}^{-1}({{\bf y}}) - H{\tilde {{\bf x}}}) - D_{\tilde {x}}^{-1}T_{\theta^x(t)}(\tilde {{\bf x}})\cdot \frac{\partial T_{\theta^x(t)}}{\partial t} (\tilde{{\bf x}}),
    \end{equation} 
    where $f(t,\tilde{{{\bf x}}}) \in C^0([0,\infty);\tilde {\mathcal{X}_0})$.  Then, it holds that there exists a unique global solution ${\tilde {\bf x}}_i(t) \in C ([0,\infty);\tilde{\mathcal{X}}_0^*)$.  Consequently if there exists a local solution ${\bf x}_{i}(t) \in C([0,T];\mathcal{X}_0])$ for any $T \in [0,\infty)$ and there exists a unique global solution ${\tilde {\bf x}}_i(t) \in C ([0,\infty);\tilde{\mathcal{X}}_0^*)$, then there exists a unique global solution ${\bf x}_{i}(t) \in C([0,\infty);\mathcal{X}_0^*])$.
\end{theorem}

    \begin{proof}
     Under the transport map definitions, \eqref{cont_time_ODE_noisefree} can be written as $f$.  Therefore, from Theorem 1, $f$ is locally Lipschitz in ${\bf x}$.  Then, based on the assumed properties of the transport maps, it can be shown to be locally Lipschitz in $\tilde{{\bf x}}$ and there exists an $\tilde{{\bf x}}_i(t)$ locally in $C([0,T];\tilde{\mathcal{X}_0}])$.
        
        Solving \eqref{eq: dist_cond} for the distance function gives
        \begin{equation}
        \text{dist} (\tilde{{\bf x}}_i(t),\mathcal{A}_{\tilde{x}_i}) \leq e^{- \lambda t} \text{dist} (\tilde{{\bf x}}_i(0),\mathcal{A}_{\tilde{x}_i}) + \frac{c}{\lambda}(1 - e^{- \lambda t}).
        \end{equation}
        Given that $r\geq \frac{c}{\lambda}$ and the additional assumption that $\text{dist} (\tilde{{\bf x}}_i(0),\mathcal{A}_{\tilde{x}_i})\leq r$,
        \begin{equation}
        \text{dist} (\tilde{{\bf x}}_i(t),\mathcal{A}_{\tilde{x}_i}) \leq e^{- \lambda t} r + \frac{c}{\lambda}(1 - e^{- \lambda t}) \leq r.
        \end{equation}
        Thus, we have a compact subset
        $\tilde{\mathcal{X}}_0^*\subset \tilde{\mathcal{X}}_0$ where $\tilde{\mathcal{X}}_0^* = \{ \tilde{{\bf x}}_i(t) \in \tilde{\mathcal{X}}_0: \text{dist} (\tilde{{\bf x}}_i(t),\mathcal{A}_{\tilde{x}_i})\leq r\}$ where $r>\frac{c}{\lambda}$.  By subset inheritance, there exists an $\tilde{{\bf x}}_i(t)$ locally in $C([0,T];\tilde{\mathcal{X}_0^*}])$.

        Since $\tilde {\mathcal{X}_0}^*$ is compact and $f$ is continuous on $[0,T] \times \tilde {\mathcal{X}_0}^*$, it holds that
        \begin{equation}
            L =\sup_{(t,\tilde{{{\bf x}}}) \in [0,T] \times \tilde{\mathcal{X}}_0^*} \| f(t,\tilde{{\bf x}})\| < \infty
        \end{equation}
        for any given finite $T$.
        Therefore, $\tilde{{\bf x}}$ is Lipschitz continuous on every finite interval and there exists a uniform Lipschitz constant $L$ as defined above such that
        \begin{equation}
            \| \tilde{{\bf x}}(t) - \tilde{{\bf x}}(s)\| \leq L |t - s|, \quad \quad \forall \quad t,s \in [0,T].
        \end{equation}
        Let us assume that there exists a maximal time $T_{\max} < \infty$.  By the Lipschitz continuity, $\tilde{{\bf x}}$ is Cauchy as $t \rightarrow T_{\max}$ and since $\tilde{\mathcal{X}}_0^*$ is compact, there exists an $\tilde{{\bf x}}^*$ such that
        \begin{equation}
            \tilde{{\bf x}}^* = \lim_{t \rightarrow T_{\max}}\tilde{{\bf x}}(t) \in \tilde{\mathcal{X}}_0^*.
        \end{equation}
        Now consider restarting the ODE at $(T_{\max},\tilde{{\bf x}}^*)$.  Since $f$ is locally Lipschitz in $\tilde{{\bf x}}$, then under the Picard-Lindelöf Theorem, there exists a $\rho >0$ such that there is a unique solution $\tilde{{\bf x}}_i(t)$ locally in $C([T_{\max},T_{\max}+\rho];\tilde{\mathcal{X}_0}])$.  However, this is a contradiction as we establish existence beyond $T_{\max}$.  Thus,  $T_{\max}=\infty$.

        Therefore, under our assumptions, there must exist a unique global solution ${\tilde {\bf x}}_i(t) \in C ([0,\infty);\tilde{\mathcal{X}}_0^*)$.  Additionally, under the smoothness and invertibility assumptions of the transformation $T_{\theta_k^x}$, there must exist a corresponding unique global solution ${{\bf x}}_i(t) \in C ([0,\infty); \mathcal{X}_0^*)$ where $\mathcal{X}_0^*$ is the space $\tilde{\mathcal{X}}_0^*$ transformed back to physical space with $T_{\theta^x(t)}$.
    \end{proof}

    \begin{remark}
        The condition in \eqref{eq: dist_cond} imposes a dissipativity requirement on the latent space dynamics to ensure that the ensemble trajectories remain within a bounded neighborhood and prevents unbounded growth of the solution.
    \end{remark}

    \begin{remark}
        The bounded reference sets $\mathcal{A}_{\tilde{x}_i}$ are reminiscent of attractor-like sets for the original forward model $\mathcal{G}$, depending on the underlying parameters.
    \end{remark}

    \begin{remark}
         An alternative approach to establishing global existence and uniqueness for the ECTI solution is to stitch together local intervals of existence.  This bootstrapping technique will be seen in the proceeding theorem.  In practice, however, no a priori guarantee can be made regarding the length of the local existence interval $T$.  This motivates the approach adopted here for a more practical establishment of existence and uniqueness of solutions.
    \end{remark}

\subsection{Convergence Analysis}
\label{sec: convergence}

In addition to wellposedness of the data assimilation problem that follows from the local existence and uniqueness properties of ECTI, we aim to demonstrate the convergence of the observation residual under ECTI in the noise-free setting given specified conditions.  In this section, we will take \eqref{cont_time_ODE_noisefree_latent} and demonstrate these convergence properties and establish when an exponential convergence rate can be achieved.

\begin{theorem}
    [Convergence to Observations in Latent Space]
    Let there exist a unique local solution ${\tilde {\bf x}}_i(t) \in C ([0,T_1);\tilde {\mathcal{X}_0})$ for some $T_1>0$.
    Define
    \begin{equation}
        f(t,\tilde{{{\bf x}}}) = P_{\tilde{x}\tilde{z}}\tilde{R}^{-1}(\tilde{{\bf y}} - H{\tilde {{\bf x}}}) - D_{\tilde {x}}^{-1}T_{\theta^x(t)}(\tilde {{\bf x}})\cdot \frac{\partial T_{\theta^x(t)}}{\partial t} (\tilde{{\bf x}}),
        \label{eq: f_def_thm_3}
    \end{equation} 
    where $\frac{d\tilde{{{\bf x}}}}{dt}=f(t,\tilde{{{\bf x}}}) \in C^0([0,\infty);\tilde {\mathcal{X}_0})$ and $\tilde{R}$ is fixed.  Let
    \begin{equation}
         (\tilde{{\bf y}} - H{\tilde {{\bf x}}})^T\tilde{R}^{-1}\left(\frac{d\tilde{{{\bf y}}}}{dt} +HD_{\tilde {x}}^{-1}T_{\theta^x(t)}(\tilde {{\bf x}})\cdot \frac{\partial T_{\theta^x(t)}}{\partial t} (\tilde{{\bf x}})\right)  \leq \delta (\tilde{{\bf y}} - H{\tilde {{\bf x}}})^T\tilde{R}^{-1}H P_{\tilde{x}\tilde{z}}\tilde{R}^{-1}(\tilde{{\bf y}} - H{\tilde {{\bf x}}}) ,
        \label{eq: slow_vary_transport_constraint}
    \end{equation}
    where $0\leq\delta<1$. If there exists a function $V(\tilde{{{\bf x}}}(t))$ on the latent observed subspace such that $\frac{d}{dt}V(\tilde{{{\bf x}}}(t)) \leq 0$ and we assert that $P_{\tilde{z}\tilde{z}}$ is positive definite and $P_{\tilde{z}\tilde{z}} \succeq \gamma(t) I$ for $\gamma(t)>0\text{ } \forall t$ and $\int_{0}^{\infty} \gamma(t) \,dt = \infty$, then it holds that $V(\tilde{{{\bf x}}}(t))$ converges. Additionally, if $\gamma(t)$ is uniformly bounded below by a constant $\gamma^*$ for a given time interval, the convergence is exponential.
\end{theorem}

\begin{proof}
    Assume that there exists a unique local solution ${\tilde {\bf x}}_i(t) \in C ([0,T_1);\tilde {\mathcal{X}_0})$
    and define
    \begin{equation}
        V(\tilde{{\bf x}}) = \frac{1}{2}\| \tilde{{\bf y}}-H\tilde{{\bf x}}\|^2_{\tilde{R}^{-1}}.
        \label{eq: V}
    \end{equation}

    $V$ by construction is non-negative so it is bounded below by $0$.  Additionally, there exists a feasible equilibrium point if $\tilde{{\bf y}}=H\tilde{{\bf x}}$, $V=0$.  We want to show that $\frac{d}{dt}V(\tilde{{{\bf x}}}(t)) \leq 0$.

    Differentiating $V(\tilde{{{\bf x}}}(t))$ with respect to time yields
    \begin{align}
        \frac{d}{dt}V(\tilde{{{\bf x}}}(t)) &= (\tilde{{\bf y}}-H\tilde{{\bf x}})^T \tilde{R}^{-1} \cdot \left(\frac{d\tilde{{{\bf y}}}}{dt}-H \cdot \frac{d\tilde{{{\bf x}}}}{dt}\right).
    \end{align}

    Substituting in $f(t,\tilde{{{\bf x}}})$ and  applying the definition in \eqref{eq: f_def_thm_3} yields
    \begin{equation}
        \frac{d}{dt}V(\tilde{{{\bf x}}}(t)) = (\tilde{{\bf y}}-H\tilde{{\bf x}})^T \tilde{R}^{-1} \cdot\left(\frac{d\tilde{{{\bf y}}}}{dt}-H \cdot \left[P_{\tilde{x}\tilde{z}}\tilde{R}^{-1}(\tilde{{\bf y}} - H{\tilde {{\bf x}}}) - D_{\tilde {x}}^{-1}T_{\theta^x(t)}(\tilde {{\bf x}})\cdot \frac{ \partial T_{\theta^x(t)}}{\partial t} (\tilde{{\bf x}})\right]\right).
    \end{equation}

    This expression can be separated into two parts as
    \begin{align}
        \frac{d}{dt}V(\tilde{{{\bf x}}}(t)) = &-(\tilde{{\bf y}}-H\tilde{{\bf x}})^T \tilde{R}^{-1}H P_{\tilde{x}\tilde{z}}\tilde{R}^{-1}(\tilde{{\bf y}} - H{\tilde {{\bf x}}}) \label{eq: thm_3_exp_1}\\
        &+(\tilde{{\bf y}}-H\tilde{{\bf x}})^T \tilde{R}^{-1}\left(\frac{d\tilde{{{\bf y}}}}{dt} + HD_{\tilde {x}}^{-1}T_{\theta^x(t)}(\tilde {{\bf x}})\cdot \frac{\partial T_{\theta^x(t)}}{\partial t} (\tilde{{\bf x}})\right) \label{eq: thm_3_exp_2}.
    \end{align}

By the assumption in \eqref{eq: slow_vary_transport_constraint}, it follows that
   \begin{align}
        \frac{d}{dt}V(\tilde{{{\bf x}}}(t)) \leq &-(1-\delta)(\tilde{{\bf y}}-H\tilde{{\bf x}})^T \tilde{R}^{-1}H P_{\tilde{x}\tilde{z}}\tilde{R}^{-1}(\tilde{{\bf y}} - H{\tilde {{\bf x}}}) \label{eq: thm_3_exp_1}.
    \end{align}

Assuming that $||\tilde{{\bf y}} - H{\tilde {{\bf x}}}||_{\tilde{R}^{-1}H P_{\tilde{x}\tilde{z}}\tilde{R}^{-1}}>0$ to ensure the right hand side of \eqref{eq: thm_3_exp_1} is nonzero,
\begin{align}
        \frac{d}{dt}V(\tilde{{{\bf x}}}(t)) < &-\frac{(1-\delta)}{2}(\tilde{{\bf y}}-H\tilde{{\bf x}})^T \tilde{R}^{-1}H P_{\tilde{x}\tilde{z}}\tilde{R}^{-1}(\tilde{{\bf y}} - H{\tilde {{\bf x}}}) \label{eq: thm_3_exp_1}.
    \end{align}

    Assuming $\tilde{R}^{-1}$ is symmetric positive definite and $H P_{\tilde{x}\tilde{z}}=P_{\tilde{z}\tilde{z}}$ is assumed to be positive definite, we have that  
       \begin{equation}
        \frac{d}{dt}V(\tilde{{{\bf x}}}(t)) < 0,
        \label{eq:v_negative}
    \end{equation}
    indicating that the function is decreasing for all $t < T_{1}$.

  Now assume a unique local solution ${\tilde {\bf x}}_i(t)$ exists on $C ([T_1,2T_1+\epsilon];\tilde {\mathcal{X}_0})$ for some $\epsilon > 0$.  Therefore, $\tilde {{\bf x}}_i(0)=\tilde {{\bf x}}_0$ and $\tilde {{\bf x}}_i(T_1)=\tilde {{\bf x}}_0'$ are independent.  We can show that \eqref{eq:v_negative} holds for $t\leq 2T_1+\epsilon$ and so $V({\tilde {\bf x}}_0') < V({\tilde {\bf x}}_0)$.
    We assume that we may inductively restart in this manner, then since $\tilde{{\bf y}}$ is fixed and $V(\tilde{{\bf x}}(t))$ is non-negative, we eventually have
        $\lim_{t\rightarrow \infty}V(\tilde{{{\bf x}}}(t))=0$,
    giving convergence of the observation residual.

    As $P_{\tilde{z}\tilde{z}} \succeq \gamma(t) I$ for some $\gamma(t) > 0$, it then holds from \eqref{eq: thm_3_exp_1} that
    \begin{equation}
        \frac{d}{dt}V(\tilde{{{\bf x}}}(t)) < -\frac{\gamma(t)(1-\delta)}{2}(\tilde{{\bf y}}-H\tilde{{\bf x}})^T \tilde{R}^{-1}\tilde{R}^{-1}(\tilde{{\bf y}} - H{\tilde {{\bf x}}}).
    \end{equation}
    Assuming that $\tilde{R}^{-1}$ is symmetric positive definite, it is diagonalizable such that $\tilde{R}^{-1}\tilde{R}^{-1} = Q \Lambda^2Q$,
    where the columns of $Q$ make up the eigenvectors of  $\tilde{R}^{-1}$ and $\Lambda$ is a diagonal matrix where the eigenvalues are the diagonal entries.  There must exist some $\lambda_{min}$ of $\tilde{R}^{-1}$.  We can show that $\tilde{R}^{-1}\tilde{R}^{-1} \succeq \lambda_{min} \tilde{R}^{-1}$.  So it holds that
    \begin{equation}
        \frac{d}{dt}V(\tilde{{{\bf x}}}(t)) < -\frac{\gamma(t) \lambda_{min}(1-\delta)}{2}(\tilde{{\bf y}}-H\tilde{{\bf x}})^T\tilde{R}^{-1}(\tilde{{\bf y}} - H{\tilde {{\bf x}}}).
    \end{equation}
    By the definition of $V(\tilde{{{\bf x}}}(t))$ in \eqref{eq: V},
    \begin{equation}
        \frac{d}{dt}V(\tilde{{{\bf x}}}(t)) < -\frac{\gamma(t) \lambda_{min}(1-\delta)}{2}\cdot 2V(\tilde{{{\bf x}}}(t)).
    \end{equation}
    This is of the form
    $
        \frac{d}{dt}V(\tilde{{{\bf x}}}(t)) < -c \gamma(t) V(\tilde{{{\bf x}}}(t)),
    $
    where $c=\lambda_{min}(1-\delta)$.  This is a form that the Grönwall inequality can be applied to obtain
    \begin{equation}
        V(\tilde{{{\bf x}}}(t)) < V(\tilde{{{\bf x}}}(0)) e^{-c\int_{0}^{t} \gamma(s) \,ds}.
        \label{eq: exp_rate}
    \end{equation}
    Given the assumption that $\int_{0}^{\infty} \gamma(t) \,dt = \infty$, the observation residual converges in the latent space.  Furthermore, if $\gamma(t)$ is uniformly
    bounded below by a positive constant $\gamma^*$ for a given time interval, then
        $V(\tilde{{{\bf x}}}(t))
        < V(\tilde{{{\bf x}}}(0))e^{-c\gamma^*t}$,
    and the convergence is exponential.
\end{proof}

\begin{corollary}
    Suppose the assumptions of the preceding theorem hold and, additionally, suppose that the observation transport map $T_{\theta^y(t)}=T_{\theta^g(t)}$ is affine $\forall t>0$ such that
    \begin{equation}
        {\bf y} = T_{\theta^y(t)}(\tilde{{\bf y}}) = A_{\tilde{y}}(t)\tilde{{\bf y}} + {\bf b}_{\tilde{y}},
        \label{eq: affine}
    \end{equation}
    where $A_{\tilde{y}}(t) \in \mathbb{R}^{p \times p}$ is nonsingular and $b_{\tilde{y}} \in \mathbb{R}^{p}$.  Let
    \begin{equation}
        A_{\tilde{y}} := \sup_{t \geq0} \| A_{\tilde{y}}(t)\|^2_{\tilde{R}^{-1}} < \infty.
        \label{eq: Ay_sup}
    \end{equation}
    Then, the observation residual in physical space preserves the same rate of convergence as the latent space residual.
\end{corollary}

\begin{proof}
    Recall the definition in \eqref{eq: V}.  Similarly, we can define
    \begin{equation}
        V_2({\bf x}) = \frac{1}{2}\| {\bf y} -H{\bf x}\|^2_{\tilde{R}^{-1}}.
        \label{eq: V_2}
    \end{equation}
    Utilizing that $T_{\theta^y(t)}=T_{\theta^g(t)}$ and the affine definition in \eqref{eq: affine}, we can show 
    \begin{equation}
        V_2({\bf x}) = \frac{1}{2}\| A_{\tilde{y}}(t)(\tilde{\bf y} -H\tilde{{\bf x}})\|^2_{\tilde{R}^{-1}}.
    \end{equation}
    Then, applying \eqref{eq: Ay_sup} while relating \eqref{eq: V} and \eqref{eq: V_2} gives
    \begin{equation}
        V_2({\bf x}) \leq  A_{\tilde{y}} V(\tilde{{\bf x}}).
        \label{eq: V_relation}
    \end{equation}
    By \eqref{eq: exp_rate} and  \eqref{eq: V_relation},
    \begin{equation}
        \| {\bf y} - H{\bf x}\|^2_{R^{-1}} \leq A_{\tilde{y}} V(\tilde{{{\bf x}}}(0)) e^{-c\int_{0}^{t} \gamma(s) \,ds},
    \end{equation}
    which gives the same rate for observation residual convergence in the physical space.
    
\end{proof}

\begin{remark}
    The inequality in \eqref{eq: slow_vary_transport_constraint} is referred to as a slow-varying transport condition.  It ensures that the contribution of the time-dependent transport maps to the evolution of the observation residual remains controlled relative to the Kalman-based update in latent space.
\end{remark}

\begin{remark}
    $P_{\tilde{z}\tilde{z}}$ is not guaranteed to be positive definite when the dimension of the latent observation vector exceeds $N-1$, as rank$(P_{\tilde{z}\tilde{z}}) \leq N-1 $.  Nevertheless, $P_{\tilde{z}\tilde{z}}$ at least remains positive semidefinite in this regime, but this is insufficient for guaranteed convergence of the observation residual to $0$. Under a weaker decay condition on the observation residual dynamics, convergence of the observation residual can still be established in this rank-deficient case. 
\end{remark}

%% file: sections/results.tex
\section{Numerical Examples}
\label{sec:NumericalExamples}
This section presents several numerical experiments to illustrate the properties of the iterative ECTI framework. Section \ref{sec: ex1} serves two properties: (i) to validate that ECTI reduces to EKI when the transports are taken to be identity maps and (ii) to demonstrate the distributional preservation property of ECTI under non-Gaussian distributions. Next, Section~\ref{sec: ex2} analyzes the continuous-in-time limit ODE for the ECTI update and its analytical properties.  Finally, Section~\ref{sec: ex3} highlights the algorithm's performance for parameter estimation in fluid dynamics. All experiments are implemented in Python and run using an Apple M3 CPU.

\subsection{Example 1: ECTI Consistency \& Comparison with EKI}
\label{sec: ex1}

In this example, the objective is to compare ECTI and EKI under different transport maps and prior distributions.  For Gaussian priors, the identity map is suitable, and ECTI should yield a similar posterior distribution.  For non-Gaussian priors, however, ECTI employs a nontrivial transport map distinguishing it from EKI and likely resulting in distinct posterior distributions.  Additionally, we seek to showcase how ECTI can preserve the non-Gaussian prior structure.

We consider two prior distributions.  First, a two-dimensional Gaussian prior centered at $(2,2)$ with standard deviation $0.3$.  Second, a two-dimensional bimodal Gaussian mixture with modes centered at $(-2,-2)$ and $(2,2)$, each with standard deviation $0.3$.  Letting $m=p=2$, the initial ensemble is sampled from each distribution and the observation is set at $(0.5,0.5)$ for the Gaussian example and $(0,0)$ for the bimodal example.  An ensemble size of $N=50$, The initial ensemble is generated by independently sampling from the specified prior distribution.  $H=F=I$, and $R=0.1I$ are set. Each example is performed over $5$ data assimilation cycles.

To construct the transport maps, we train a neural spline flow over the $50$ ensemble members to learn $\theta_k^x$ such that $T_{\theta_k^x}$ and $T_{\theta_k^y}$ map from $\mathcal{N}(0, I)$ to non-Gaussian priors using autoregressive quadratic splines.  Each flow consists of $4$ spline layers with hidden dimension $64$, two residual blocks per layer, and $8$ spline bins.  Training minimizes negative log-likelihood using ReLU activation, the Adam optimizer, a learning rate of $10^{-3}$, weight decay of $10^{-6}$, and $500$ epochs.  Map approximations are fine-tuned after each of the $5$ assimilation cycles.  Both cases show approximate agreement between the ECTI ensemble and the true posterior.

\begin{figure}[htbp]
    \centering
    \begin{subfigure}[t]{0.38\textwidth}
        \centering
        \includegraphics[width=\linewidth, 
        ]{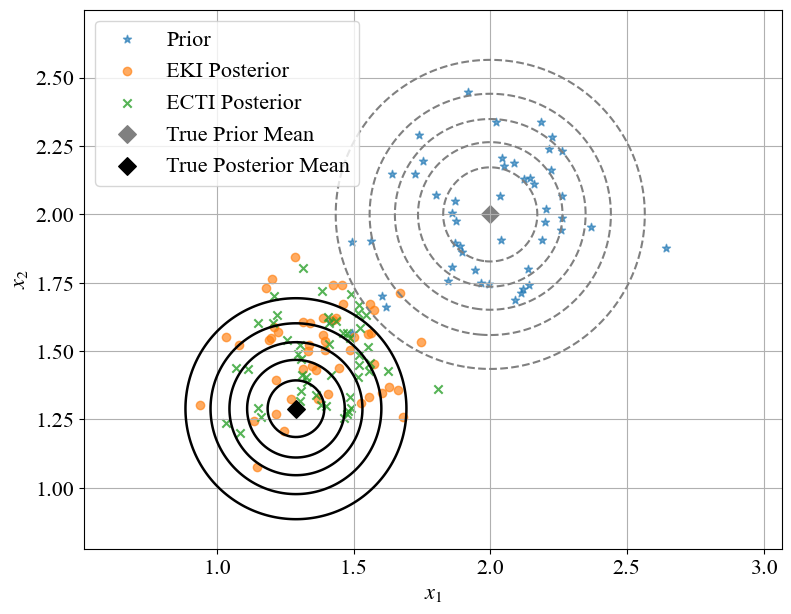}
        \caption{Gaussian Prior}
    \end{subfigure}
    \begin{subfigure}[t]{0.3\textwidth}
        \centering
        \includegraphics[width=\linewidth]{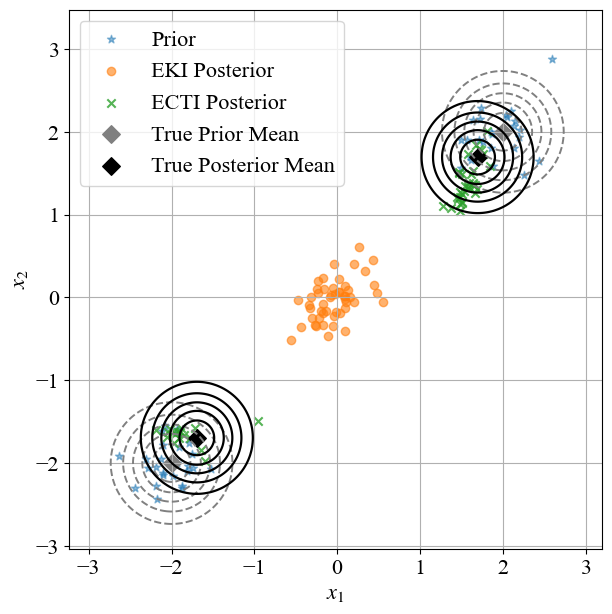}
        \caption{Bimodal Prior}
    \end{subfigure}
    \caption{Example 1: Gaussian and Bimodal Priors After $k=5$ Iterations of ECTI and EKI}
    \label{fig:exp1b}

\end{figure}

Figure \ref{fig:exp1b} shows how under non-Gaussian conditions, the resulting ensemble under ECTI is significantly different from EKI. EKI resulted in a Gaussian posterior in both cases whereas, ECTI better preserves the bimodal prior structure.  The observation is chosen in a low density region between the two high density regions of the bimodal distribution. As we see in the Gaussian prior, both ensembles move consistently towards the observation.  However, in the case of the bimodal prior, EKI loses the bimodal distribution's shape and ensemble members move towards the observation; whereas, ECTI still maintains the bimodal shape.

\subsection{Example 2: Noise-Free Analytical Convergence Validation of ECTI}
\label{sec: ex2}

In this example, we numerically validate the latent space convergence analysis in Section \ref{sec: convergence}.  Specifically, we aim to validate the convergence theorem presented in this section.  We will consider two cases: (i) when the transport map $T_{\theta^x(t)}$ is fixed in time and (ii) when $T_{\theta^x(t)}$ is changing.  

For both cases, we choose an ensemble size $N=25$ with $m=n=2$, $\mathcal{G}=I$, $H=\begin{bmatrix}0 & I\end{bmatrix}$, and $R=0.04I$.  The initial ensemble is generated under a normal distribution $\mathcal{N}(0,I)$.  The true solution is $\tilde{\bf u}^{true}=(\tilde{x}_1^{true},\tilde{x}_2^{true})=(2,-1)$.  The observation is noise-free such that $\tilde{\bf y}=H\tilde{\bf u}^{true}$.  For each case, under these conditions, we solve the continuous-in-time limit ODE defined in \eqref{eq: f_def_thm_3} under the combination of 4th order and 5th order adaptive Runge-Kutta (RK45) over the psuedo-time interval $t\in[0,15]$.  We record $V(t)$ as defined in \eqref{eq: V}, the minimum eigenvalue of $P_{\tilde{z}\tilde{z}}$, and the value of $\tilde{x}(t)$ over the time interval.

\begin{figure}[htbp]
    \centering
    \begin{subfigure}[t]{0.32\textwidth}
        \centering
        \includegraphics[width=\linewidth]{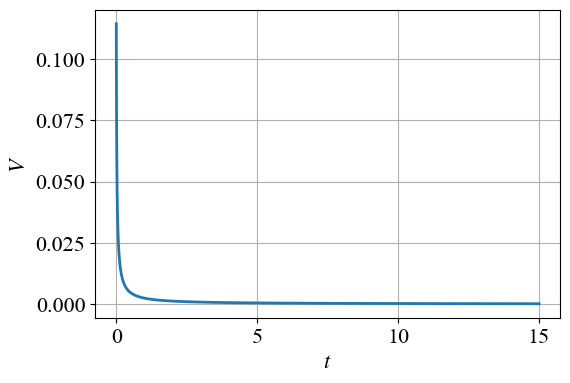}
        \caption{$V(t)$}
    \end{subfigure}
    \begin{subfigure}[t]{0.32\textwidth}
        \centering
        \includegraphics[width=0.97\linewidth]{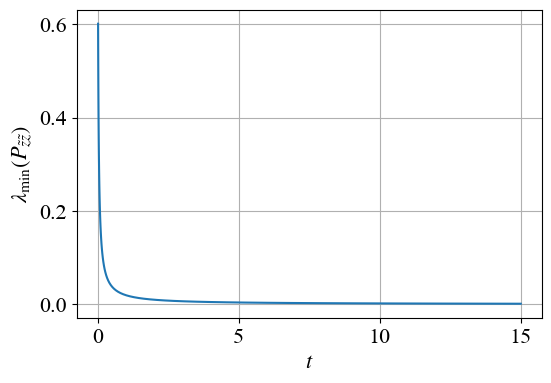}
        \caption{$\lambda_{min}(P_{\tilde{z}\tilde{z}})$}
    \end{subfigure}
    \begin{subfigure}[t]{0.3\textwidth}
        \centering
        \includegraphics[width=\linewidth]{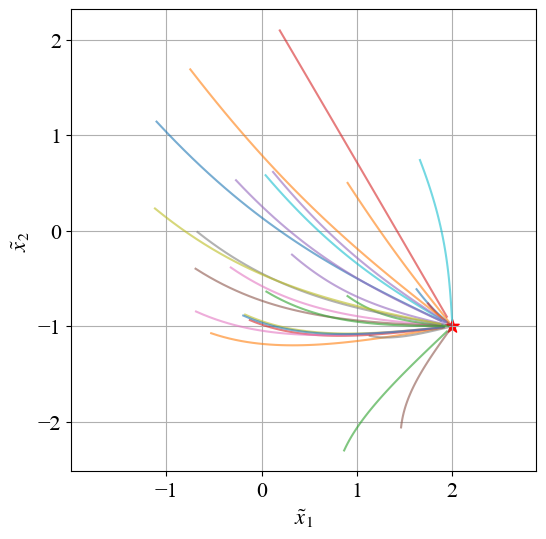}
        \caption{Ensemble Member Convergence in Parameter Space}
    \end{subfigure}
    \caption{Example 2: Convergence Analytics for Identity Transport Map}
    \label{fig:exp2_identity}

\end{figure}

\begin{figure}[htbp]
    \centering
    \begin{subfigure}[t]{0.33\textwidth}
        \centering
        \includegraphics[width=\linewidth]{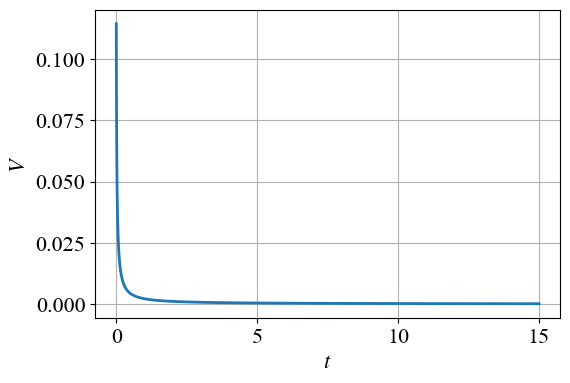}
        \caption{$V(t)$}
    \end{subfigure}
    \begin{subfigure}[t]{0.33\textwidth}
        \centering
        \includegraphics[width=0.97\linewidth]{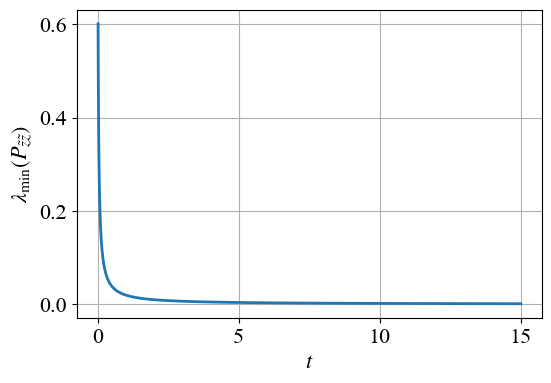}
        \caption{$\lambda_{min}(P_{\tilde{z}\tilde{z}})$}
    \end{subfigure}
    \begin{subfigure}[t]{0.33\textwidth}
        \centering
        \includegraphics[width=\linewidth]{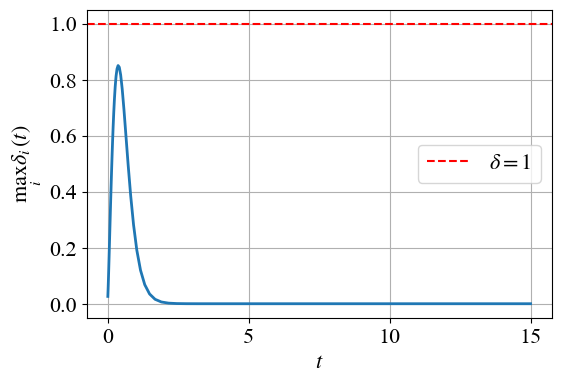}
        \caption{Slow-varying Transport Condition}
    \end{subfigure}
    \begin{subfigure}[t]{0.33\textwidth}
        \centering
        \includegraphics[width=\linewidth]{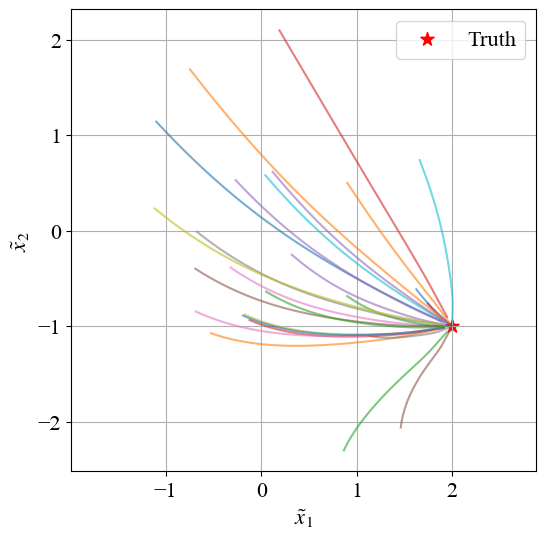}
        \caption{Ensemble Member Convergence in Parameter Space}
    \end{subfigure}
    \caption{Example 2: Convergence Analytics for A Decaying Nonlinear Transport Map}
    \label{fig:exp2_nonlinear}

\end{figure}

\begin{figure}[htbp]
    \centering
    \begin{subfigure}[t]{0.33\textwidth}
        \centering
        \includegraphics[width=\linewidth]{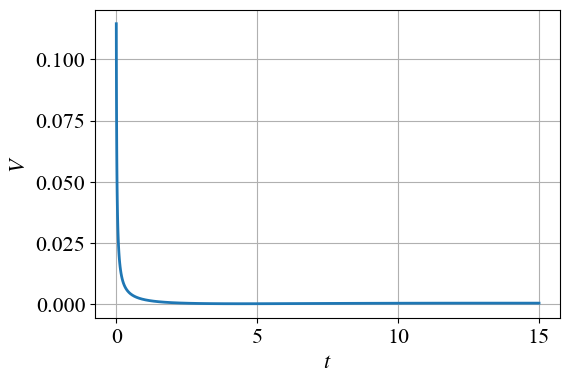}
        \caption{$V(t)$}
    \end{subfigure}
    \begin{subfigure}[t]{0.33\textwidth}
        \centering
        \includegraphics[width=0.97\linewidth]{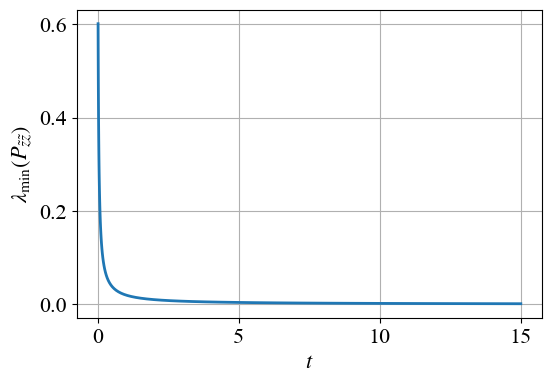}
        \caption{$\lambda_{min}(P_{\tilde{z}\tilde{z}})$}
    \end{subfigure}
    \begin{subfigure}[t]{0.33\textwidth}
        \centering
        \includegraphics[width=\linewidth]{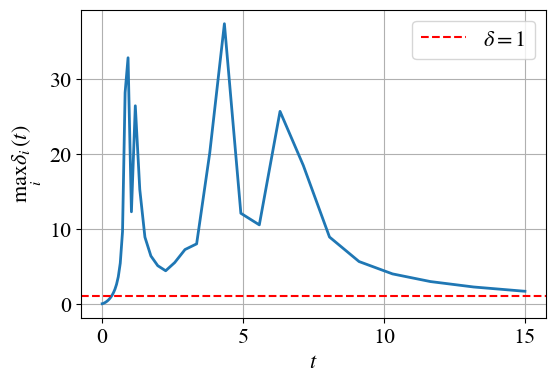}
        \caption{Slow-varying Transport Condition}
    \end{subfigure}
    \begin{subfigure}[t]{0.33\textwidth}
        \centering
        \includegraphics[width=\linewidth]{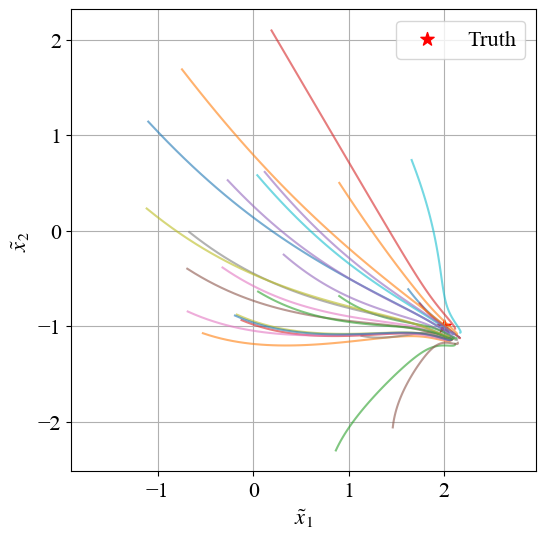}
        \caption{Ensemble Member Convergence in Parameter Space }
    \end{subfigure}
    \caption{Example 2: Convergence Analytics for A Decaying Nonlinear Transport Map That Violates the Slow-Varying Transport Condition}
    \label{fig:exp2_nonlinear_violation}

\end{figure}

We first consider the static case with an identity map $T_{\theta^x(t)}=I$ for ECTI.  Figure \ref{fig:exp2_identity} shows that $V(t)$ decreases monotonically , $\lambda_{min}(P_{\tilde{z}\tilde{z}})$ follows similarly but remains positive for all non-negative eigenvalues as required, and all ensemble members converge to the true solution in latent space.  The maximum $\delta$ across ensemble members as defined in \eqref{eq: slow_vary_transport_constraint} is $0$ as the map is static.   Thus, the convergence theorem assumptions hold and the observation residual converges in latent space.  This is consistent with Section \ref{sec: fixed_maps} concerning convergence.

We then consider a dynamic-in-time case with $T_{\theta^x(t)}({\bf x},t)= {\bf x} + 0.05e^{-5t}\tanh({\bf x})$.  
This map is selected to investigate whether the developed convergence theorem holds when an explicit time dependence is present, while introducing additional nonlinear complexity.  Figure \ref{fig:exp2_nonlinear} illustrates results consistent with the time-independent case.
Since the map depends explicitly on time, we evaluate the maximum $\delta$ across ensemble members at each $t$ given by
$\max_{i \in \{1,2,...,N\}} \sigma_i (t)$
where $\sigma_i (t)$ makes \eqref{eq: slow_vary_transport_constraint} computed under the 2-norm a strict equality.  These values remain bounded within $[0,1)$, thereby satisfying the slow-varying transport condition of the convergence theorem.

Finally, we also consider $T_{\theta^x(t)}({\bf x},t)= {\bf x} + 0.4e^{-0.2t}\tanh({\bf x})$, which has stronger nonlinearity and slower function decay.  Figure \ref{fig:exp2_nonlinear_violation} shows that the maximum $\delta$ violates the $[0,1)$ bound.  While $V$ still converges, the ensemble trajectories fail to converge to the truth.

\subsection{Example 3: Parameter Estimation Application of ECTI to Porous Media}
\label{sec: ex3}

In this final example, we investigate the effectiveness of utilizing ECTI for parameter estimation in heterogeneous porous media, considering numerically simulated subsurface fields with high permeability regions surrounded by a lower permeability background.  Such fields present challenging inverse problems due to spatial heterogeneity and potentially non-Gaussian parameter distributions \cite{Xu2015}.  The governing equation is\begin{equation}
-\nabla\!\cdot\!\big(\kappa(\mathbf{x})\,\nabla p(\mathbf{x})\big)={\bf 0}
\quad \text{in } \Omega=(0,1)^2.
\label{eq: Darcy}
\end{equation}
where $p(\mathbf{x})$ is the pressure fields and $\kappa(\mathbf{x})$ is the permeability parameter field.  Dirichlet boundary conditions \(p=1\) on \(\{x_1=0\}\), \(p=0\) on \(\{x_1=1\}\), and homogeneous Neumann conditions on the remaining boundaries are supplied.

We consider a two-dimensional domain $\Omega$ discretized on a $32 \times 32$ grid, with $1024$ parameters to estimate.   The representative prior ranges $\kappa \in [10^{-3},10^{2}]$.   We generate an ensemble of $N_{train}=1000$ parameter vectors and run the forward model to form the augmented vectors $ \{ {\bf x}_1, {\bf x}_2, ..., {\bf x}_{N_{train}} \}$ to represent the pre-processed training data used to construct the transport maps.  We pre-process the data by applying PCA to reduce the parameter dimension to $100$, denoting the reduced representations as $\{ {\hat{\bf x}_1}, {\hat{\bf x}_2}, ..., \hat{\bf x}_{N_{train}} \}$.

The reduced ensemble is used to learn the transformation from its underlying distribution to a Gaussian latent distribution.  
We utilize a RealNVP normalizing flow architecture \cite{Dinh2017} with $6$ affine coupling layers and hidden dimension $128$.  The model is trained offline using ReLU activation over $500$ epochs with Adam, batch size $64$, learning rate $2 \times 10^{-4}$, and early stopping after $50$ epochs. Transport maps remain fixed throughout ECTI cycles for efficiency.

The forward model is given by a finite difference discretization of \eqref{eq: Darcy} with  $H=\begin{bmatrix}
    0 & I
\end{bmatrix}$, $R=0.1I$, and $N=200$.  The $N$ ensemble members are a subset from the $N_{train}$ augmented state realizations.  We consider noise-free observations given by the full pressure field generated from the true permeability.  To account for scale invariance of the forward model, the permeability field is normalized by its spatial mean within the forward model.  Furthermore, to improve parameter realization, the truth was selected from the training set and the starting data assimilation ensemble is constrained to the same parameter range as the truth.

\begin{figure}[htbp]
    \centering
    \begin{subfigure}[t]{0.3\textwidth}
        \centering
        \includegraphics[width=\linewidth]{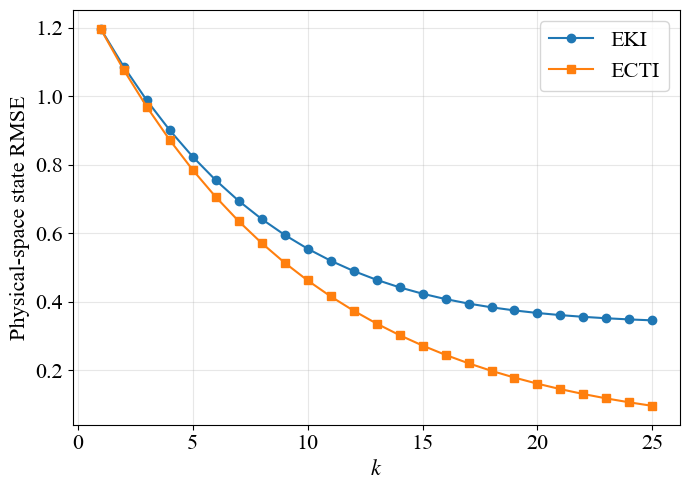}
        \caption{State RMSE}
    \end{subfigure}
    \begin{subfigure}[t]{0.3\textwidth}
        \centering
        \includegraphics[width=\linewidth]{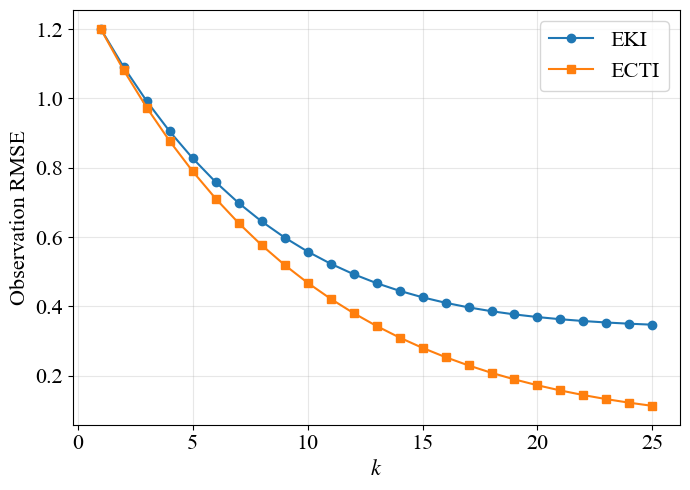}
        \caption{Observation RMSE}
    \end{subfigure}
    \begin{subfigure}[t]{0.8\textwidth}
        \centering
        \includegraphics[width=\linewidth]{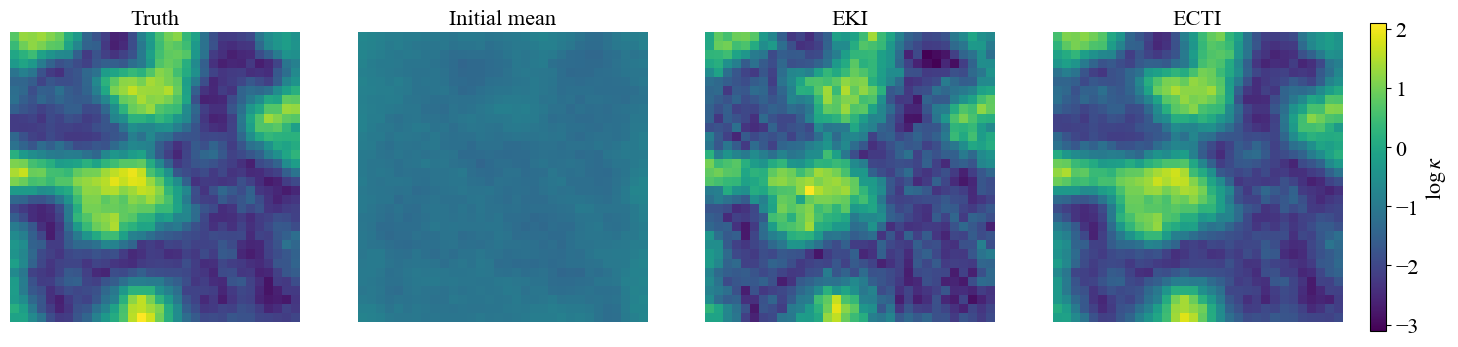}
        \caption{Permeability Visualizations at $k=25$}
    \end{subfigure}
    
    \caption{Example 3: Parameter Estimation for Heterogeneous Darcy Flow}
    \label{fig:exp3}

\end{figure}

Figure \ref{fig:exp3} compares the parameter estimation performance of ECTI and EKI.  The results indicate that ECTI achieves a lower state RMSE and observation RMSE in fewer assimilation cycles than EKI for this given test case.  This improvement is also reflected in the reconstructed ensemble-mean permeability field at the final assimilation cycle, for which the ECTI estimate exhibits closer similarity to the truth than the EKI estimate.  These results indicate the applicability of ECTI for improving accuracy in parameter estimation tasks.

%% file: sections/conclusion.tex
\section{Conclusion}
\label{sec:Conclusion}

In this work, we utilized measure transport to develop the iterative ECTI framework.  The framework is suitable for solving inverse problems with underlying non-Gaussian distributions.  We demonstrated that the framework preserves distributional structure more favorably than EKI in some settings and may improve accuracy in parameter estimation tasks. We also developed the noise-free theoretical analysis of the iterative ECTI method by deriving the continuous-in-time ODE of the analysis update and proposing conditions under which existence, uniqueness, and convergence properties hold.

This work motivates several future directions.  From an algorithmic perspective, the examples promote further exploration of machine learning-based transport map construction for data assimilation methods. From an analysis perspective, this work motivates extending the convergence theory of ECTI in physical space beyond affine maps and studying the properties of the iterative method in the noisy case.  Additionally, the presented analysis of the ECTI algorithm does not consider the recomputation of the predicted observation ensemble under the forward operator.  The continuous-in-time formulation and analysis under this variant of the ECTI algorithm where the recomputation occurs is also of interest for future exploration.

\section*{Acknowledgments}
H. G. Chipilski acknowledges the support from the U.S. Department of Energy, Office of Science, Advanced Scientific Computing Research (ASCR) Applied Mathematics Program, under Grant DE-SC0026871. He also acknowledges support from Florida State University’s CRC Seed Grant (047080). R. Baptista acknowledges support from the Natural Sciences and Engineering Research Council of Canada 
under award RGPIN2026-07896.  J. Valyou and S. Lee were partially supported by the U.S. National Science Foundation under Grant DMS-220840 and the U.S. Department of Energy, Office of Science, Energy Earthshots Initiatives under Award Number DE-SC-0024703.